\documentclass[10pt]{amsart}
\usepackage[T1]{fontenc}
\usepackage[utf8]{inputenc}
\usepackage{lmodern}
\usepackage[letterpaper,margin=1.21in]{geometry}
\usepackage{amsmath,amssymb,amsthm,mathtools}
\usepackage{microtype}
\usepackage{enumitem}
\usepackage{tikz-cd}
\usepackage{xcolor}
\usepackage[pagebackref]{hyperref}
\hypersetup{colorlinks=true,linkcolor=blue,citecolor=blue,
  urlcolor=blue,pdftitle={Graphic arrangement groups are torsion-free and residually finite}}
\renewcommand*{\backrefalt}[4]{%
  \ifcase #1 \or $\uparrow$\,#2\else $\uparrow$\,#2\fi}

\setlist[enumerate]{itemsep=3pt,topsep=5pt}
\numberwithin{equation}{section}

\newtheorem{theorem}{Theorem}[section]
\newtheorem{proposition}[theorem]{Proposition}
\newtheorem{lemma}[theorem]{Lemma}
\newtheorem{corollary}[theorem]{Corollary}
\theoremstyle{definition}

\newtheorem{example}[theorem]{Example}

\newtheorem{remark}[theorem]{Remark}

\newcommand{\C}{\mathbb{C}}
\newcommand{\Z}{\mathbb{Z}}
\newcommand{\Q}{\mathbb{Q}}
\newcommand{\A}{\mathcal{A}}
\newcommand{\B}{\mathcal{B}}
\newcommand{\Conf}{\operatorname{Conf}}
\newcommand{\MC}{\operatorname{MaxCl}}
\newcommand{\Cl}{\operatorname{Cl}}
\newcommand{\gr}{\operatorname{gr}}
\newcommand{\Aut}{\operatorname{Aut}}
\newcommand{\rank}{\operatorname{rank}}

\newcommand{\cd}{\operatorname{cd}}
\newcommand{\vcd}{\operatorname{vcd}}
\newcommand{\hol}{\mathfrak{h}}
\newcommand{\frt}{\mathfrak{t}}

\newcommand{\ncl}[2]{\left\langle\!\left\langle #1\right\rangle\!\right\rangle_{#2}}

\begin{document}

\title{Graphic arrangement groups are torsion-free and residually finite}
\author{Thomas Koberda}
\address{Department of Mathematics,
University of Virginia,
Charlottesville, VA 22904, USA}
\email{tmk5a@virginia.edu}
\urladdr{https://sites.google.com/view/koberdat/}

\author{Alexander I. Suciu}
\address{Department of Mathematics,
Northeastern University,
Boston, MA 02115, USA}
\email{a.suciu@northeastern.edu}
\urladdr{https://suciu.sites.northeastern.edu/}

\date{\today}

\begin{abstract}
Let $P_\Gamma$ be the fundamental group of the complement of the graphic
arrangement associated to a finite simple graph $\Gamma$. We show that for any two
nonadjacent vertices $v$ and $w$, the vertex-deletion maps identify
$P_\Gamma$ with the fiber product of $P_{\Gamma-v}$ and $P_{\Gamma-w}$
over $P_{\Gamma-\{v,w\}}$. Consequently, $P_\Gamma$ embeds in the product
of the pure braid groups of the maximal cliques of $\Gamma$, with image
the subgroup of compatible tuples. This answers a question of Cohen and
Falk, and shows that every graphic arrangement group is normally
poly-free (hence torsion-free, of finite cohomological dimension, and
satisfying the Farrell--Jones conjecture), residually torsion-free
nilpotent (hence residually finite), bi-orderable, and linear. In
particular, the torsion-freeness question attributed to Orlik and the
residual finiteness question going back to Zariski have positive answers
for graphic arrangements. The
associated graded Lie ring of $P_\Gamma$ decomposes in the
same way, is torsion-free, and is isomorphic to the integral holonomy Lie
ring; this yields a new proof and an integral refinement of the graphic
LCS formula conjectured by Schenck and Suciu, and proved by Lima-Filho
and Schenck.
\end{abstract}



\maketitle
\setcounter{tocdepth}{1}
\tableofcontents

\section{Introduction}
\label{sec:intro}

This paper is concerned with two long-standing questions about the
fundamental groups of complements of complex hyperplane arrangements:
whether they are torsion-free, a question often attributed to Orlik,
and whether they are residually finite, a special case of a question
going back to Zariski on the fundamental groups of complements of plane
algebraic curves. We answer both questions affirmatively for graphic
arrangements.

\subsection{Torsion in arrangement groups}
Let $\A$ be a finite arrangement of complex hyperplanes in $\C^N$, with
complement $M(\A)=\C^N\setminus\bigcup_{H\in\A}H$ and fundamental group
$G(\A)=\pi_1(M(\A))$. Whether every such arrangement group is torsion-free
was asked by Falk and Randell \cite[Problem~2.3]{FalkRandell00}; the
question is also recorded in \cite[Question~5.11]{Arrangements}, where it
is attributed to Orlik.

The answer is positive whenever $M(\A)$ is aspherical, since $G(\A)$ then
has a finite-dimensional classifying space, namely $M(\A)$ itself. The
question of which arrangements are aspherical, or $K(\pi,1)$, has a long
history; see \cite[\S\S2.4 and~3]{FalkRandell00}. The prototypical
example is the braid arrangement in~$\C^k$, whose complement, the
configuration space of $k$ ordered points in~$\C$, is aspherical by work
of Fadell and Neuwirth \cite{FadellNeuwirth}. Their iterated fibration
argument applies more generally to the fiber-type arrangements of Falk
and Randell \cite{FalkRandell85}, which are precisely the supersolvable
arrangements \cite{Terao86}. Deligne \cite{Deligne72} proved that
complexified real simplicial arrangements, among them the reflection
arrangements of finite Coxeter groups, are aspherical, and Bessis
\cite{Bessis} proved the same for the reflection arrangements of all
finite complex reflection groups.

In general, however, the complement is not aspherical, even for very
simple arrangements. By a theorem of Hattori \cite{Hattori}, the
complement of $n$ affine hyperplanes in general position in~$\C^\ell$,
with $n>\ell\ge2$, has the homotopy type of the $\ell$-skeleton of the
$n$-torus, endowed with its standard cell structure; thus its fundamental
group is $\Z^n$, while its $\ell$-th homotopy group is nonzero. By
deconing, it follows that a \emph{generic} central arrangement of rank
$r\ge3$, that is, one in which any $r$ of the hyperplanes are linearly
independent, is aspherical only if it is Boolean, that is, only if it
has exactly $r$ hyperplanes. The arrangement in $\C^3$ defined by
$xyz(x+y+z)=0$ is the simplest example \cite[\S2.4]{FalkRandell00}. For
such arrangements, $G(\A)$ is free abelian; in general, however, when $M(\A)$
is not aspherical, few tools are available for deciding whether $G(\A)$
is torsion-free.

\subsection{Residual finiteness}
\label{subsec:intro-rf}
A group is \emph{residually finite} if each of its nontrivial elements
survives in some finite quotient, that is, if it embeds in its profinite
completion. For the fundamental group of a connected space $X$, this
means that every homotopically nontrivial loop in $X$ acts nontrivially
by deck transformations on some finite regular cover of~$X$. When $X$ is
a complex algebraic variety, these covers are again algebraic, by the
Riemann existence theorem, and so the profinite completion of
$\pi_1(X)$ is the algebraic fundamental group of~$X$. Whether
$\pi_1(X)$ is always residually finite is a well-known question, often
attributed to Serre; Toledo \cite{Toledo} answered it in the negative,
with examples of smooth projective varieties. As Toledo points out,
crediting Fulton, Zariski had already raised this question for the
complements of plane algebraic curves $C\subset\mathbb{CP}^2$
\cite[Ch.~VIII, \S1 and App.~1]{Zariski71}, whose fundamental groups he
had studied in connection with the existence of algebraic functions of
two variables with branch curve~$C$ \cite{Zariski29}. For such
complements, the question remains open; Ye and Zhu \cite{YeZhu} recently
showed that these groups are linear, and hence residually finite, for
curves of degree at most five.

Arrangement groups are fundamental groups of complements of plane curves
of a special kind. Indeed, by the Lefschetz-type theorem of Zariski, in
the form proved by Hamm and L\^e \cite{HammLe}, the intersection of
$M(\A)$ with a generic two-dimensional affine subspace of $\C^N$ has the
same fundamental group as $M(\A)$, via the inclusion, so that $G(\A)$ is
the fundamental group of the complement of an arrangement of lines
in~$\C^2$. An arrangement group is residually finite whenever it is
residually torsion-free nilpotent, as is the case for fiber-type
arrangements \cite{FalkRandell85,FalkRandell88}, and Marin
\cite[Prop.~2]{Marin} established residual finiteness for the reflection
arrangements of many complex reflection groups. In general, however, the
question \cite[Question~5.13]{Arrangements} remains open; for affine line
arrangements, it was raised, together with the torsion-freeness
question, in \cite[Problem~1.9]{KoberdaSuciu}.

\subsection{Graphic arrangements and the main theorem}
Graphic arrangements, which are built from finite simple graphs as
in \eqref{eq:graphic-definition} below, form a natural test class for
both questions. When $\Gamma$ is chordal, the graphic arrangement
$\A_\Gamma$ is supersolvable, its complement is an iterated fibration
with aspherical fibers, and its group is an iterated semidirect product
of free groups; see, e.g., \cite[Rem.~4.6]{CohenFalk} and the references
therein. In this case, both questions have positive answers. Already for
the four-cycle, though, $\A_\Gamma$ is a generic arrangement of four
hyperplanes of rank three, and so its complement is not aspherical
(Example~\ref{ex:C4}); in fact, the complement is aspherical if and only
if $\Gamma$ is chordal (Proposition~\ref{prop:aspherical}). In this paper we
show that all graphic arrangement groups are torsion-free and residually
finite, by realizing each of them as a subgroup of a finite product of
pure braid groups.

Let $\Gamma$ be a finite simple graph with vertex set $V$
and edge set $E\Gamma$. Set
\begin{equation}
\label{eq:graphic-definition}
 \A_\Gamma=\{H_{ij}:\{i,j\}\in E\Gamma\},\qquad
 H_{ij}=\{z\in\C^V:z_i=z_j\},
 \qquad U_\Gamma=M(\A_\Gamma),
\end{equation}
and write $P_\Gamma=\pi_1(U_\Gamma)$. For $S\subseteq V$, let $\Gamma[S]$
be the induced (full) subgraph. Forgetting coordinates gives maps
\[
 p_S\colon U_\Gamma\longrightarrow U_{\Gamma[S]},
 \qquad d_S=(p_S)_*:P_\Gamma\longrightarrow P_{\Gamma[S]}.
\]
We abbreviate $\Gamma[V\setminus\{v\}]$ to $\Gamma-v$, and the associated
homomorphism to $d_v$. A clique is a nonempty subset of $V$ on which the
induced graph is complete, and $\MC(\Gamma)$ is the set of maximal
cliques. For a clique $S$, we write $P_S$ for
$P_{\Gamma[S]}$, the pure braid group on $|S|$ labeled strands.

\begin{theorem}
\label{thm:main}
Let $\Gamma$ be a finite simple graph.
\begin{enumerate}[label=\textup{(\roman*)}]
\item \label{t1}
If $v,w$ are distinct nonadjacent vertices, the vertex-deletion
maps induce an isomorphism
\begin{equation}
\label{eq:main-pullback}
 P_\Gamma\xrightarrow{\ \cong\ }
 P_{\Gamma-v}\mathbin{\times_{P_{\Gamma-\{v,w\}}}}P_{\Gamma-w},
 \qquad g\longmapsto(d_vg,d_wg).
\end{equation}
\item \label{t2}
The homomorphism
\begin{equation}
\label{eq:main-cliques}
 \rho_\Gamma \colon P_\Gamma\longrightarrow
 \prod_{S\in\MC(\Gamma)}P_S,
 \qquad g\longmapsto(d_Sg)_S,
\end{equation}
is injective.
\item \label{t3}
The group $P_\Gamma$ is normally poly-free: it has a chain of normal
subgroups, of length at most $\sum_{S\in\MC(\Gamma)}(|S|-1)$, with free
successive quotients. In particular, $P_\Gamma$ is torsion-free.
\end{enumerate}
\end{theorem}

Here the fiber product in \eqref{eq:main-pullback} is the subgroup of the
direct product consisting of the pairs with the same image in
$P_{\Gamma-\{v,w\}}$. Throughout, nonadjacent vertices are assumed to be
distinct. We use the conventions $P_0=P_1=1$, and the empty
product of groups is the trivial group, so graphs without vertices and
graphs with isolated vertices are allowed. We fix a basepoint of
$U_\Gamma$ with pairwise distinct coordinates, and use
its coordinate projections as basepoints of the smaller complements; all
deletion maps are then based, and all deletion diagrams commute. The
statements of Theorem~\ref{thm:main} do not depend on any of these 
choices; see the beginning of Section~\ref{sec:cliques}.

In part~\ref{t3}, a group $G$ is called \emph{poly-free} if it has a
chain of subgroups $1=G_0\le G_1\le\cdots\le G_r=G$ of some finite
length $r$, each normal in the next, such that every quotient
$G_i/G_{i-1}$ is a free group; no
finiteness condition is imposed on these free groups. If the $G_i$ can
all be chosen to be normal in $G$, then $G$ is called \emph{normally
poly-free} \cite{BKW}. If the chain can be
chosen so that all the quotients are free groups of finite rank, then $G$
is called \emph{poly-(finitely generated free)}. Such a
group has a finite classifying space; see, e.g., \cite[Ch.~7]{Geoghegan}.
Pure braid groups, and more generally the groups of fiber-type
arrangements, are poly-(finitely generated free). The groups $P_\Gamma$
are poly-(finitely generated free) for many graphs, including some for
which $U_\Gamma$ is not aspherical, but not for all of them
(Example~\ref{ex:polyfree}). For instance, if $\Gamma$ is the wheel
$W_4$, the cone over a four-cycle, then $P_\Gamma$ is not of type
$\mathrm{FP}_4$, so it is poly-free but not poly-(finitely generated
free). Thus, part~\ref{t3} cannot be strengthened to the latter property
in general.

Pure braid groups are torsion-free, residually torsion-free nilpotent,
residually finite, bi-orderable, and linear, and they have solvable word
problem. Since these properties pass to finitely generated subgroups and
to finite direct products, we obtain the following consequences of
Theorem~\ref{thm:main}\ref{t2}, proved in Section~\ref{sec:cliques}.

\begin{corollary}
\label{cor:residual-intro}
For every finite simple graph $\Gamma$, the group $P_\Gamma$ has the
following properties:
\begin{enumerate}[label=\textup{(\roman*)}]
\item \label{r1} it is residually torsion-free nilpotent;
\item \label{r2} it is residually finite;
\item \label{r3} it is bi-orderable;
\item \label{r4} it is linear over $\C$;
\item \label{r5} it is torsion-free;
\item \label{r6} it has solvable word problem.
\end{enumerate}
The same holds for the fundamental groups of the projectivized complement
and of the decones of $\A_\Gamma$.
\end{corollary}

\subsection{Consequences}
Part~\ref{t2} of Theorem~\ref{thm:main} answers both parts of a question of
Cohen and Falk \cite[Problem~5.13]{CohenFalk}: every graphic arrangement
group embeds, via the maximal-clique map, in a product of pure braid
groups. Part~\ref{t1} also determines the image of this embedding. By
Corollary~\ref{cor:limit}, $P_\Gamma$ is the limit of the pure braid
groups $P_S$ over the poset of cliques of $\Gamma$, so the image of
$\rho_\Gamma$ consists exactly of the tuples that agree on pairwise
intersections of maximal cliques. More generally, if $V=V_1\cup V_2$ and
no edge of $\Gamma$ joins $V_1\setminus V_2$ to $V_2\setminus V_1$, then
$P_\Gamma$ is the fiber product of $P_{\Gamma[V_1]}$ and
$P_{\Gamma[V_2]}$ over $P_{\Gamma[V_1\cap V_2]}$, and the same holds for
the associated graded and the integral holonomy Lie rings
(Corollaries~\ref{cor:separator} and~\ref{cor:separator-lie}). This
contains Theorem~\ref{thm:main}\ref{t1}, the decompositions along cliques
of \cite[Prop.~4.4]{CohenFalk}, and an integral form of the holonomy
pullback used by Lima-Filho and Schenck in their proof of the graphic LCS
formula.

By part~\ref{t3} of Theorem~\ref{thm:main}, the group $P_\Gamma$ has
finite cohomological dimension, at most $\sum_{S\in\MC(\Gamma)}(|S|-1)$;
it is bounded below by the rank of $\A_\Gamma$ (Corollary~\ref{cor:cd}).
Both bounds are attained for suitable graphs, but $P_\Gamma$ need not
have a finite classifying space (Example~\ref{ex:polyfree}). The
finiteness of $\cd P_\Gamma$ settles a point left open in
\cite[\S7]{CohenFalk}, where it is noted
that the graphic braid group $B_\Gamma$ may have infinite cohomological
dimension, and that it is not clear whether this can happen for
$P_\Gamma$. Here, after identifying $V$ with $\{1,\ldots,n\}$, the group
$B_\Gamma$ is the quotient of the preimage of $\Aut(\Gamma)\subseteq S_n$
under the natural map $B_n\to S_n$ by the kernel of the surjection
$P_n\to P_\Gamma$ induced by the inclusion $\Conf_n(\C)\subseteq U_\Gamma$
\cite[Def.~7.3]{CohenFalk}. It contains $P_\Gamma$ as a normal subgroup
with quotient $\Aut(\Gamma)$ \cite[Thm.~7.4]{CohenFalk}, and can be viewed
as the orbifold fundamental group of $U_\Gamma/\Aut(\Gamma)$
\cite[Rem.~7.5]{CohenFalk}. Since $P_\Gamma$ has finite index in
$B_\Gamma$, the latter is virtually torsion-free, of finite virtual
cohomological dimension (Remark~\ref{rem:cd}).

By a theorem of Br\"uck, Kielak, and Wu \cite[Thm.~A]{BKW}, the $K$- and
$L$-theoretic Farrell--Jones conjecture, with finite wreath products and
coefficients in an additive category, holds for all normally poly-free
groups. By part~\ref{t3} of Theorem~\ref{thm:main}, it therefore holds
for $P_\Gamma$, and hence also for $B_\Gamma$
(Corollary~\ref{cor:fjc}).

For graphic arrangements, Corollary~\ref{cor:residual-intro} answers
\cite[Question~5.13]{Arrangements}, as well as
\cite[Question~5.16]{Arrangements}, which asks whether arrangement groups
are residually (torsion-free) nilpotent. By the theorem of Hamm and L\^e,
it also answers both parts of \cite[Problem~1.9]{KoberdaSuciu} for the
line arrangements obtained as generic plane sections of graphic
arrangements. Moreover, graphic arrangement groups are bi-orderable, so
the approach to the torsion-freeness question via orderability proposed
by Falk and Randell \cite[\S2.4]{FalkRandell00} succeeds for this class.

The fiber-product structure also controls the lower central series of $P_{\Gamma}$. 
For a group $G$, write 
\[
\gr(G)=\bigoplus_{k\ge1}\gamma_kG/\gamma_{k+1}G
\] 
for the associated graded Lie ring of its lower central series, and $\phi_k(G)$
for the rank of $\gr_k(G)=\gamma_kG/\gamma_{k+1}G$. For an arrangement
$\A$, let $\hol_\Z(\A)$ be the integral holonomy Lie ring of its group
(Section~\ref{subsec:holonomy}). There is a natural epimorphism
$\Psi\colon\hol_\Z(\A)\to\gr(G(\A))$ \cite[Prop.~5.1]{Markl-Papadima},
\cite[Prop.~5.2]{PapadimaSuciu04},
which is an isomorphism over $\Q$, since arrangement complements
are formal \cite{Brieskorn73,Sullivan77}.

\begin{theorem}
\label{thm:intro-lcs}
Let $\Gamma$ be a finite simple graph.
\begin{enumerate}[label=\textup{(\roman*)}]
\item \label{l1}
If $v,w$ are nonadjacent vertices, the maps $d_v$ and $d_w$ induce an
isomorphism of graded Lie rings
\[
 \gr(P_\Gamma)\xrightarrow{\ \cong\ }
 \gr(P_{\Gamma-v})\times_{\gr(P_{\Gamma-\{v,w\}})}\gr(P_{\Gamma-w}).
\]
\item \label{l2}
Each lower central series quotient $\gr_k(P_\Gamma)$ is a finitely
generated free abelian group.
\item \label{l3}
The ranks $\phi_k(P_\Gamma)$ are given by the graphic LCS formula
\eqref{eq:lcs-formula}, in terms of the numbers of cliques of $\Gamma$.
\item \label{l4}
The map $\Psi\colon\hol_\Z(\A_\Gamma)\to\gr(P_\Gamma)$ is an isomorphism 
of graded Lie rings. In particular, $\hol_\Z(\A_\Gamma)$ is torsion-free in
each degree.
\end{enumerate}
\end{theorem}

Part~\ref{l2} extends to all graphic arrangement groups a basic property
of pure braid groups; it follows from \cite[Thm.~4.2]{FalkRandell85} for
chordal graphs, from \cite[Thm.~2.4 and Prop.~7.1]{PapadimaSuciu06}
for $K_4$-free graphs, and from~\cite{JP98} for hypersolvable graphs.
Part~\ref{l2} reflects special features of graphic
arrangements: for arbitrary arrangements, the LCS quotients may have
torsion. The first such example, described in
\cite[Ex.~10.7]{Suciu01}, is the MacLane arrangement, whose group $G$
satisfies $\gr_5(G)\cong\Z^{87}\oplus\Z_2^4\oplus\Z_3$. Torsion occurs even
for complexified real arrangements, and, answering a question from
\cite[Question~8.7]{Suciu01}, Artal Bartolo, Guerville-Ball\'e, and
Viu-Sos showed that it is not determined by the intersection lattice
\cite[Thm.~3.3 and Cor.~3.5]{ArtalGuervilleViuSos}.
Part~\ref{l3} gives a new proof of the graphic LCS
formula, conjectured by Schenck and Suciu \cite[Conj.~6.16]{SchenckSuciu}
and proved by Lima-Filho and Schenck \cite[Thm.~1.2]{LimaFilhoSchenck}.
Their proof uses the holonomy Lie algebra and the formality of
arrangement complements, whereas ours is purely group-theoretic. The key
observation, proved in Section~\ref{sec:lcs}, is that the semidirect
product decomposition behind Theorem~\ref{thm:main}\ref{t1} is an
almost-direct product, so that the results of Falk and Randell apply.

Part~\ref{l4} computes the holonomy Lie algebra of a graphic arrangement
integrally, not just over $\Q$, and thus strengthens the results
of Lima-Filho and Schenck, who work with the rational holonomy Lie
algebra; for $K_4$-free graphs, it also follows from
\cite[Thm.~2.4 and Prop.~7.1]{PapadimaSuciu06}. For an arbitrary
arrangement, $\Psi$ is an isomorphism over $\Z$
in degrees at most three \cite[Thm.~7.3]{Porter-Suciu-ejm20}. In degree four, 
$\Psi$ can fail to be injective. The two lattice-isomorphic arrangements of
\cite{ArtalGuervilleViuSos} have the same holonomy Lie ring, while
$\gr_4$ has $\Z_2$-torsion for one of them and is torsion-free for the
other \cite[Thm.~3.3]{ArtalGuervilleViuSos}. Since $\Psi$ is onto and
$\Psi\otimes\Q$ is an isomorphism, $\hol_4$ must then have nontrivial
$2$-torsion, which $\Psi$ kills for the second arrangement. The proof
of part~\ref{l4} runs the fiber-product argument a second time, now for
holonomy Lie rings, where it is purely algebraic.

\subsection{Idea of the proof}
\label{subsec:idea}
The key step is part~\ref{t1} of Theorem~\ref{thm:main}. For nonadjacent
$v,w$, the complement $U_\Gamma$ is itself a fiber product of spaces,
\begin{equation}
\label{eq:topological-pullback}
 U_\Gamma=U_{\Gamma-v}\times_{U_{\Gamma-\{v,w\}}}U_{\Gamma-w},
\end{equation}
via the two coordinate projections, since no defining inequality of
$U_\Gamma$ involves both $z_v$ and $z_w$. The forgetful maps in this
square are in general not fibrations (Example~\ref{ex:notbundle}), so
\eqref{eq:main-pullback} is not a formal consequence of
\eqref{eq:topological-pullback}. Its content is that $\pi_1$ nevertheless
carries this pullback of spaces to a pullback of groups.

To prove this fact, we start from the graph $\Omega=K_{m+2}\setminus\{vw\}$ 
on the vertex set $V$, where $m=|V|-2$. Removing the single hyperplane
$H_{vw}$ from the braid arrangement makes $z_v$ and $z_w$ move
independently over the configuration space of the remaining $m$ points.
Hence $U_\Omega$ is a bundle over $\Conf_m(\C)$ whose fiber is a product
of two punctured planes, and $P_\Omega=(A\times B)\rtimes C$, where the
pure braid group $C=P_m$ acts on the free groups $A$ and $B$ separately
(Proposition~\ref{prop:one-nonedge}). The group $P_\Gamma$ is the quotient
of $P_\Omega$ by the normal closure of meridians about the hyperplanes
$H_{ij}$ for the nonedges $\{i,j\}\neq\{v,w\}$ of $\Gamma$, and each of
these meridians can be chosen to lie in exactly one of $A$, $B$, and $C$.
An elementary lemma about semidirect products (Lemma~\ref{lem:quotient})
shows that killing such elements preserves the product structure; the
quotient is $(A'\times B')\rtimes C'$, and the quotients $A'\rtimes C'$,
$B'\rtimes C'$, and $C'$ are the smaller graphic groups $P_{\Gamma-w}$,
$P_{\Gamma-v}$, and $P_{\Gamma-\{v,w\}}$. Part~\ref{t2} follows from
part~\ref{t1} by induction on the number of vertices, and part~\ref{t3}
follows from part~\ref{t2}. The argument uses a special feature of the
hyperplanes $z_i=z_j$: indeed, removing a single one of them makes two
coordinates independent, and the pieces into which $P_\Gamma$ decomposes
are again pure braid groups.
\subsection{Relation to existing work}
Cohen and Falk study the same groups and maximal-clique maps in
\cite{CohenFalk}. They prove that $\rho_\Gamma$ is injective when $\Gamma$
is $K_4$-free, and more generally when no two $4$-cliques of $\Gamma$
share a $3$-clique \cite[Thms.~5.5 and~5.9]{CohenFalk}. They also
establish injectivity for a graph whose $4$-cliques do share $3$-cliques
\cite[Ex.~5.11]{CohenFalk} and for every graph on at most six
vertices \cite[Rem.~5.12]{CohenFalk}, and they ask which graphs have an
injective maximal-clique map, and which graphic groups embed in a product
of pure braid groups \cite[Problem~5.13]{CohenFalk}.
Theorem~\ref{thm:main}\ref{t2} answers both questions: every finite
simple graph does. In \cite[Rem.~4.11]{CohenFalk} it is noted that
$P_\Gamma$ may be realized as the limit of a diagram of pure braid groups
indexed by the nerve of the family of maximal cliques;
Corollary~\ref{cor:limit} proves that the natural map from $P_\Gamma$ to
this limit is an isomorphism for every finite graph. For the graph of
\cite[Ex.~5.11]{CohenFalk}, namely $K_6$ with the edges $\{4,5\}$ and
$\{1,6\}$ removed, our argument is immediate: with $\{v,w\}=\{4,5\}$,
both $\Gamma-4$ and $\Gamma-5$ are copies of $K_5$ with one edge removed.

Pure braid groups cannot be replaced by free groups here. For a clique
$S$, the group $P_S$ is a retract of $P_\Gamma$
\cite[Prop.~4.7]{CohenFalk}, and $P_4$ is not residually free
\cite{CFR12}. Together with \cite[Thm.~5.5]{CohenFalk}, this shows
that $P_\Gamma$ embeds in a direct product of free groups if and only if
$\Gamma$ is $K_4$-free.

\subsection{Organization}
Sections~\ref{sec:prelim}--\ref{sec:general-pullback} prove
Theorem~\ref{thm:main}\ref{t1}, Section~\ref{sec:cliques} proves
parts~\ref{t2} and~\ref{t3} and derives the consequences described above,
and Section~\ref{sec:lcs} proves Theorem~\ref{thm:intro-lcs}.

\subsection{Acknowledgements}
The proof strategy for Theorem~\ref{thm:main} was developed by the
authors while discussing possible approaches to the
Orlik Conjecture with ChatGPT Astra;
specifically, Lemma~\ref{lem:quotient} was suggested by
the AI. The proofs were also checked for correctness by ChatGPT and by
Claude Opus~5.5, and AI-based assistants were used in the computations
that informed this work. All arguments have been checked by the authors,
who take full responsibility for the content of the paper.
TK is partially supported by NSF grant DMS-2349814.

\section{Deletion, meridians, and pure braid groups}
\label{sec:prelim}

\subsection{Meridians and deletion}
Let $\A$ be a finite arrangement of affine hyperplanes in $\C^N$. A
\emph{based meridian} about $H\in\A$ is a loop that travels from the
basepoint along a path, its \emph{access path}, to the boundary of a
small disk transverse to $H$
at a point lying on no other hyperplane of $\A$, goes once around that
boundary circle in the positive direction, and returns along the same
path. Different choices yield conjugate elements of $\pi_1(M(\A))$; see
the proof of Lemma~\ref{lem:filling}. For a subset $T$ of a group $G$, we
write $\ncl{T}{G}$ for the normal closure of $T$ in $G$.

\begin{lemma}
\label{lem:filling}
If $\B\subseteq\A$ are finite arrangements of affine hyperplanes
in $\C^N$, the inclusion $M(\A)\subseteq M(\B)$ induces a
surjection
\[
 \pi_1(M(\A))\longrightarrow\pi_1(M(\B))
\]
whose kernel is the normal closure of one based meridian about each
hyperplane of $\A\setminus\B$.
\end{lemma}

\begin{proof}
Since each hyperplane has real codimension two, every loop in
$M(\B)$ can be pushed off the hyperplanes of $\A\setminus\B$
relative to the basepoint; this proves surjectivity.

Now suppose that a loop in $M(\A)$ bounds a disk in $M(\B)$. After
a small perturbation relative to the boundary, the disk is smooth,
transverse to the hyperplanes of $\A\setminus\B$, and disjoint
from their pairwise intersections, which have real codimension at least
four. It then meets $\bigcup(\A\setminus\B)$ in finitely many
interior points, each lying on exactly one hyperplane. Removing small
disks around these points shows that the original loop is a product of
conjugates of the boundaries of the removed disks, each of which is a
meridian, or the inverse of a meridian, about a hyperplane of
$\A\setminus\B$.

Any two meridians about the same hyperplane $H$ are conjugate in
$\pi_1(M(\A))$. Indeed, the set of points of $H$ lying on no other
hyperplane of $\A$ is connected, being the complement of finitely many
hyperplanes in $H$ (or a point, if $N=1$), and moving the transverse disk
along a path in this set changes the meridian only by conjugation. Hence
the kernel is normally generated by one meridian about each hyperplane of
$\A\setminus\B$. Conversely, each such meridian bounds its
transverse disk in $M(\B)$, and so lies in the kernel.
\end{proof}

In particular, if $|V|=n$ and $a_{ij}$ denotes a based meridian about
$H_{ij}$ in the braid arrangement, then
\begin{equation}
\label{eq:meridian-quotient}
 P_\Gamma\cong
 P_n\big/\ncl{a_{ij}:\{i,j\}\notin E\Gamma}{P_n}.
\end{equation}
This is the usual description of graphic arrangement groups as quotients
of pure braid groups; compare \cite[\S4]{CohenFalk}. When
$\B$ is the localization of $\A$ at a flat,
Lemma~\ref{lem:filling} is also proved, with explicit basepoint
conventions, in \cite[Lem.~3.27]{CFR20}.

\begin{remark}
\label{rem:two-deletions}
Two kinds of deletion occur below. Deleting an \emph{edge} $e$ removes the
single hyperplane $H_e$ and gives a surjection
$P_\Gamma\twoheadrightarrow P_{\Gamma\setminus e}$. Forgetting a
\emph{vertex} $v$ amounts to deleting all the hyperplanes $H_{iv}$, after
which the complement becomes $U_{\Gamma-v}\times\C$. Thus $d_v$ is
surjective, and its kernel is the normal closure of the meridians about
the hyperplanes $H_{iv}$.
\end{remark}

\subsection{Configuration spaces}
For $m\geq0$, put
\[
 \Conf_m(\C)=\{(z_1,\ldots,z_m)\in\C^m:z_i\ne z_j\text{ for }i\ne j\},
 \qquad P_m=\pi_1(\Conf_m(\C)),
\]
so that $\Conf_0(\C)$ is a point. Write $F_m$ for the free group of rank
$m$, with $F_0=1$. The following lemma is well known; we include a
proof for the reader's convenience.

\begin{lemma}
\label{lem:braids}
Forgetting the last point gives a locally trivial bundle
\[
 \Conf_{m+1}(\C)\longrightarrow\Conf_m(\C)
\]
with fiber $\C$ minus $m$ points, which admits a continuous section. All
these configuration spaces are aspherical, and there is a split exact
sequenceF
\begin{equation}
\label{eq:fn-sequence}
 1\longrightarrow F_m\longrightarrow P_{m+1}
 \longrightarrow P_m\longrightarrow1.
\end{equation}
In particular, every $P_m$ is poly-(finitely generated free), and hence
torsion-free.
\end{lemma}

\begin{proof}
Near a given configuration, choose pairwise disjoint disks around its
points. Small motions of the points extend to homeomorphisms of the plane
that are supported in these disks and depend continuously on the points;
applying the inverses of these homeomorphisms to the last coordinate
gives a local trivialization. This is the planar case of the
Fadell--Neuwirth fibration \cite{FadellNeuwirth}. A continuous section is
obtained by placing the extra point on the positive real axis at
\[
 R(q)=2+\max\bigl(0,\max_i|q_i|-1\bigr),
\]
where the inner maximum is taken to be $0$ for the empty configuration;
note that $R(q)>|q_i|$ for all $i$.

The fiber deformation retracts onto a wedge of $m$ circles, and so is
aspherical. Starting from $\Conf_0(\C)$ and $\Conf_1(\C)$, the long exact
homotopy sequence shows inductively that every $\Conf_m(\C)$ is
aspherical. In particular, $\pi_2$ of the base vanishes, so the
fundamental group of the fiber injects, and the section splits the
resulting sequence~\eqref{eq:fn-sequence}.
Induction on $m$ using \eqref{eq:fn-sequence} shows that $P_m$ is
poly-(finitely generated free): the kernels of the maps $P_m\to P_{m-i}$
forgetting the last $i$ points, $0\le i<m$, form a chain of normal
subgroups whose successive quotients are the free groups
$F_{m-1},\ldots,F_1$. The lemma now follows.
\end{proof}

\section{The complete graph with one edge removed}
\label{sec:one-nonedge}
We first treat the case of a graphic arrangement on a
complete graph with one edge removed; the general case
is reduced to this one in Section~\ref{sec:general-pullback}.

Fix $m\geq0$, put $Q=\{1,\ldots,m\}$, and add two vertices $w=m+1$ and
$v=m+2$. Let
\[
 \Omega=K_{m+2}\setminus\{vw\},
\]
so that $U_\Omega$ consists of the configurations in which all
coordinates are distinct, except possibly $z_v$ and $z_w$.

\begin{proposition}
\label{prop:one-nonedge}
Forgetting $v$ and $w$ gives a locally trivial bundle
\begin{equation}
\label{eq:one-nonedge-bundle}
 U_\Omega\longrightarrow\Conf_m(\C)
\end{equation}
with fiber
\[
 \bigl(\C\setminus\{q_1,\ldots,q_m\}\bigr)_v
 \times
 \bigl(\C\setminus\{q_1,\ldots,q_m\}\bigr)_w
\]
over $q\in\Conf_m(\C)$. The bundle has a section, which induces an
identification
\begin{equation}
\label{eq:one-nonedge-sdp}
 P_\Omega\cong(A\times B)\rtimes C,
 \qquad A\cong F_m,\quad B\cong F_m,\quad C=P_m,
\end{equation}
in which the action of $C$ preserves each of the two factors. The pair of
vertex-deletion maps gives an isomorphism
\begin{equation}
\label{eq:one-nonedge-pullback}
 P_\Omega\cong P_{Q\cup\{w\}}\times_{P_Q}P_{Q\cup\{v\}}.
\end{equation}
Moreover, the meridians can be chosen so that
\begin{equation}
\label{eq:marking}
 a_{iv}\in A,\qquad a_{iw}\in B\quad(i\in Q),
 \qquad a_{ij}\in C\quad(i,j\in Q),
\end{equation}
and the first two families are free bases of $A$ and $B$.
\end{proposition}

\begin{proof}
Over a fixed configuration $q$ of the $Q$-coordinates, the points $z_v$
and $z_w$ move independently in $\C\setminus\{q_1,\ldots,q_m\}$, since
there is no condition $z_v\ne z_w$. Applying the homeomorphisms from the
proof of Lemma~\ref{lem:braids} to both moving coordinates gives local
trivializations of \eqref{eq:one-nonedge-bundle}, and
\begin{equation}
\label{eq:two-section}
 q\longmapsto(q,z_w=R(q),z_v=R(q)+1)
\end{equation}
is a section. Since $\pi_2(\Conf_m(\C))=0$ by Lemma~\ref{lem:braids}, the
fundamental group of the fiber injects into $P_\Omega$, and the section
yields \eqref{eq:one-nonedge-sdp}.

The projections of the fiber onto its two factors extend to the maps
from $U_\Omega$ to the two one-point configuration bundles over
$\Conf_m(\C)$, namely forgetting $v$ and forgetting $w$, and these maps
carry the section \eqref{eq:two-section} to sections of the target
bundles. Hence $d_v$ and $d_w$ are given by
\begin{equation}
\label{eq:one-nonedge-maps}
 (a,b,c)\longmapsto(b,c)\in B\rtimes C,\qquad
 (a,b,c)\longmapsto(a,c)\in A\rtimes C,
\end{equation}
respectively. In particular, $C$ preserves $A$ and $B$, and
\eqref{eq:one-nonedge-maps} identifies $P_\Omega$ with the fiber product
\eqref{eq:one-nonedge-pullback}.

It remains to choose the meridians. Let $D$ be the open unit disk, and
take the basepoint with real $Q$-coordinates in $D$, $z_w=2$, and $z_v=3$.
The inclusion $\Conf_m(D)\subseteq\Conf_m(\C)$ is a homotopy equivalence.
On $\Conf_m(D)$ the section
\eqref{eq:two-section} is $q\mapsto(q,2,3)$; we denote it by $s$.

For $i,j\in Q$, choose a based meridian $\mu$ about $z_i=z_j$ in
$\Conf_m(\C)$ whose access path $\gamma$ lies in $\Conf_m(D)$ and whose
transverse disk $\Delta\subset D^m$ is centered at a point of $H_{ij}$ on
no other $H_{kl}$ with $k,l\in Q$, and set $a_{ij}=s_*\mu\in C$. The disk
$s(\Delta)=\Delta\times\{(2,3)\}$ is smooth and meets $H_{ij}$
transversely at its center. It meets no other hyperplane of $\A_\Omega$:
the hyperplanes $z_k=z_l$ with $k,l\in Q$ and $\{k,l\}\neq\{i,j\}$ miss
$\Delta$, and the hyperplanes $z_k=z_v$ and $z_k=z_w$ miss it because
$|z_k|<1$. Thus
$a_{ij}$, with access path $s\circ\gamma$, is a based meridian about
$H_{ij}$ in $U_\Omega$. The same argument, applied to the sections
$q\mapsto(q,z_v=3)$ and $q\mapsto(q,z_w=2)$ of the one-point bundles,
shows that $d_w(a_{ij})$ and $d_v(a_{ij})$ are meridians about $H_{ij}$ in
$U_{\Omega-w}$ and $U_{\Omega-v}$, respectively.

For $i\in Q$, let $a_{iv}$ be the loop that moves only the point $z_v$:
along a path from $3$ to a point near $q_i$ that avoids the other
$Q$-coordinates, once positively around $q_i$, and back. This loop lies
in the first factor of the fiber over the basepoint, so $a_{iv}\in A$,
and is a based meridian about $H_{iv}$ in $U_\Omega$. Define
$a_{iw}\in B$ in the same way, moving only $z_w$. We see that $d_w(a_{iv})$ and
$d_v(a_{iw})$ are meridians about $H_{iv}$ and $H_{iw}$ in $U_{\Omega-w}$
and $U_{\Omega-v}$, respectively. If the access paths are chosen in the
standard nonintersecting system for the punctured plane, the elements
$a_{iv}$ and $a_{iw}$ form the usual free bases of $A$ and $B$. This
proves \eqref{eq:marking}.
\end{proof}

\section{A quotient lemma for semidirect products}
\label{sec:quotient}

The following elementary lemma describes the quotient of a semidirect
product $(A\times B)\rtimes C$ by the normal closure of elements lying in
$A$, $B$, or $C$.

\begin{lemma}
\label{lem:quotient}
Suppose that a group $C$ acts on groups $A$ and $B$, via
$c\mapsto\alpha_c$ and $c\mapsto\beta_c$, and put
$G=(A\times B)\rtimes C$, with $C$ acting diagonally. Let
$T_A\subseteq A$, $T_B\subseteq B$, and $T_C\subseteq C$, and set
\begin{align}
 N_C&=\ncl{T_C}{C},\label{eq:NC}\\
 N_A&=\ncl{
   \{\alpha_c(t):c\in C,\ t\in T_A\}
   \cup\{\alpha_n(a)a^{-1}:n\in N_C,\ a\in A\}}{A},\label{eq:NA}\\
 N_B&=\ncl{
   \{\beta_c(t):c\in C,\ t\in T_B\}
   \cup\{\beta_n(b)b^{-1}:n\in N_C,\ b\in B\}}{B}.
   \label{eq:NB}
\end{align}
Then $N_A$ and $N_B$ are $C$-invariant, the induced actions on
$A'=A/N_A$ and $B'=B/N_B$ factor through $C'=C/N_C$, and
\begin{equation}
\label{eq:quotient-main}
 G\big/\ncl{T_A\cup T_B\cup T_C}{G}
 \cong (A'\times B')\rtimes C'.
\end{equation}
Moreover,
\begin{align}
 (A\rtimes C)\big/\ncl{T_A\cup T_C}{A\rtimes C}
   &\cong A'\rtimes C',\label{eq:side-A}\\
 (B\rtimes C)\big/\ncl{T_B\cup T_C}{B\rtimes C}
   &\cong B'\rtimes C',\label{eq:side-B}
\end{align}
and the quotient in \eqref{eq:quotient-main}, with its natural maps, is
the fiber product of \eqref{eq:side-A} and \eqref{eq:side-B} over $C'$.
\end{lemma}

\begin{proof}
For $c_0\in C$, the automorphism $\alpha_{c_0}$ carries the generator
$\alpha_c(t)$ of $N_A$ to $\alpha_{c_0c}(t)$, and carries the generator
$\alpha_n(a)a^{-1}$ to
\[
 \alpha_{c_0}\bigl(\alpha_n(a)a^{-1}\bigr)
 =\alpha_{c_0nc_0^{-1}}\bigl(\alpha_{c_0}(a)\bigr)
       \alpha_{c_0}(a)^{-1},
\]
which is again of the same form, because $N_C$ is normal in $C$. Hence
$N_A$ is $C$-invariant, and similarly for $N_B$. By construction $N_C$
acts trivially on $A'$ and $B'$, so the actions descend to actions of
$C'$, and the right side of \eqref{eq:quotient-main} is defined.

Let $N=\ncl{T_A\cup T_B\cup T_C}{G}$, and let
\[
 \theta\colon G\longrightarrow(A'\times B')\rtimes C'
\]
be the natural surjection. Since $\theta$ kills $T_A$, $T_B$, and $T_C$,
we have $N\subseteq\ker\theta$, and in semidirect-product coordinates
\begin{equation}
\label{eq:whole-kernel}
 \ker\theta=(N_A\times N_B)\rtimes N_C.
\end{equation}
For the reverse inclusion, note first that $N_C\subseteq N$, since $N_C$
is generated by $C$-conjugates of elements of $T_C$, and that $N$
contains all $C$-conjugates of elements of $T_A$ and $T_B$. Moreover,
for $n\in N_C$, $a\in A$, and $b\in B$, the commutators
\[
 nan^{-1}a^{-1}=\alpha_n(a)a^{-1},
 \qquad
 nbn^{-1}b^{-1}=\beta_n(b)b^{-1}
\]
lie in $N$. Since $N$ is normal, it follows that $N_A,N_B\subseteq N$,
and hence $\ker\theta\subseteq N$ by \eqref{eq:whole-kernel}. This proves
\eqref{eq:quotient-main}.

Taking $B=1$, respectively $A=1$, in this argument gives
\eqref{eq:side-A}, respectively \eqref{eq:side-B}; the subgroups $N_A$
and $N_B$ obtained there are the ones defined above, since neither
definition involves relators from the other factor. Finally, the map
\[
 (A'\times B')\rtimes C'\longrightarrow
 (A'\rtimes C')\times_{C'}(B'\rtimes C'),
 \qquad(a,b,c)\longmapsto((a,c),(b,c)),
\]
is an isomorphism compatible with the natural maps.
\end{proof}

\section{The pullback for an arbitrary nonedge}
\label{sec:general-pullback}

We now prove Theorem~\ref{thm:main}\ref{t1}. Let $v,w$ be nonadjacent
vertices of $\Gamma$, relabel the remaining vertices as
$Q=\{1,\ldots,m\}$, and set $w=m+1$ and $v=m+2$, as in
Section~\ref{sec:one-nonedge}. Then $E\Gamma\subseteq E\Omega$, where
$\Omega=K_{m+2}\setminus\{vw\}$, so that $U_\Gamma$ is obtained from
$U_\Omega$ by deleting the hyperplanes $H_{ij}$ for the nonedges
$\{i,j\}\ne\{v,w\}$ of $\Gamma$. By Lemma~\ref{lem:filling},
\begin{equation}
\label{eq:gamma-from-omega}
 P_\Gamma\cong P_\Omega\big/
 \ncl{a_{ij}:\{i,j\}\notin E\Gamma,\ \{i,j\}\ne\{v,w\}}{P_\Omega}.
\end{equation}
With the decomposition and the meridians of
Proposition~\ref{prop:one-nonedge}, the relators in
\eqref{eq:gamma-from-omega} fall into three sets:
\begin{align}
 T_A&=\{a_{iv}:i\in Q,\ \{i,v\}\notin E\Gamma\}\subseteq A,
   \label{eq:TA-graphic}\\
 T_B&=\{a_{iw}:i\in Q,\ \{i,w\}\notin E\Gamma\}\subseteq B,
   \label{eq:TB-graphic}\\
 T_C&=\{a_{ij}:i,j\in Q,\ i<j,\ \{i,j\}\notin E\Gamma\}
     \subseteq C,\label{eq:TC-graphic}
\end{align}
and together these account for every nonedge of $\Gamma$ other than
$\{v,w\}$. Lemma~\ref{lem:quotient} therefore gives
\begin{equation}
\label{eq:gamma-sdp}
 P_\Gamma\cong(A'\times B')\rtimes C',
\end{equation}
in the notation of that lemma.

We next identify the other three groups in the deletion square. The
elements of $T_C$ are meridians about the hyperplanes $H_{ij}$ with
$\{i,j\}\subseteq Q$ a nonedge, so the description
\eqref{eq:meridian-quotient} gives
\begin{equation}
\label{eq:base-identify}
 C'=P_m/\ncl{T_C}{P_m}=P_{\Gamma[Q]}=P_{\Gamma-\{v,w\}}.
\end{equation}
Forgetting $w$ identifies $P_{\Omega-w}=P_{Q\cup\{v\}}$ with $A\rtimes C$,
and by Proposition~\ref{prop:one-nonedge} the images of the elements of
$T_A\cup T_C$ are meridians about exactly the hyperplanes that must be
deleted to pass from $\Omega-w$ to $\Gamma-w$. Hence
Lemma~\ref{lem:filling} and \eqref{eq:side-A} give
\begin{equation}
\label{eq:v-side-identify}
 P_{\Gamma-w}\cong
 (A\rtimes C)/\ncl{T_A\cup T_C}{A\rtimes C}
 \cong A'\rtimes C',
\end{equation}
and similarly
\begin{equation}
\label{eq:w-side-identify}
 P_{\Gamma-v}\cong
 (B\rtimes C)/\ncl{T_B\cup T_C}{B\rtimes C}
 \cong B'\rtimes C'.
\end{equation}
By Lemma~\ref{lem:quotient}, the factors $A'$ and $B'$ appearing here are
the same as those in \eqref{eq:gamma-sdp}.

All of these identifications are induced by coordinate projections and
inclusions of complements, which commute with one another. Hence the
deletion square
\begin{equation}
\label{eq:deletion-square}
\begin{tikzcd}[column sep=large,row sep=large]
 P_\Gamma \arrow[r,"d_v"] \arrow[d,"d_w"'] &
 P_{\Gamma-v} \arrow[d,"d_w"] \\
 P_{\Gamma-w} \arrow[r,"d_v"'] & P_{\Gamma-\{v,w\}}
\end{tikzcd}
\end{equation}
becomes the square of projections
\[
 (a,b,c)\mapsto(b,c),\qquad
 (a,b,c)\mapsto(a,c),\qquad
 (b,c)\mapsto c,\qquad(a,c)\mapsto c.
\]
Since every pair $\bigl((b,c),(a,c)\bigr)$ with a common last coordinate
has the unique preimage $(a,b,c)$, the canonical map from $P_\Gamma$ to
the fiber product is an isomorphism. This proves
Theorem~\ref{thm:main}\ref{t1}.

\begin{corollary}
\label{cor:commuting-kernels}
Let $v,w$ be nonadjacent vertices and $Q=V\setminus\{v,w\}$. The kernels
of $d_v$ and $d_w$ in $P_\Gamma$ commute elementwise and intersect
trivially, and $\ker d_v\cdot\ker d_w=\ker d_Q$. The formula
\eqref{eq:two-section} also defines a section of
$p_Q\colon U_\Gamma\to U_{\Gamma-\{v,w\}}$, which induces a splitting
\[
 P_\Gamma\cong
 (\ker d_v\times\ker d_w)\rtimes P_{\Gamma-\{v,w\}}.
\]
\end{corollary}

\begin{proof}
In \eqref{eq:gamma-sdp}, $\ker d_v=A'$, $\ker d_w=B'$, and
$\ker d_Q=A'\times B'$; these identifications are canonical. Only the
complement $C'$, and hence the semidirect-product decomposition, depends
on the choice of section.

Since $R$ is continuous on $\C^Q$ and $R(q)>|q_i|$ for all $i\in Q$
(Lemma~\ref{lem:braids}), the formula \eqref{eq:two-section} defines a
section $\sigma$ of $p_Q$ on all of $U_{\Gamma-\{v,w\}}$. On
$\Conf_m(\C)\subseteq U_{\Gamma-\{v,w\}}$ it is the section of
Proposition~\ref{prop:one-nonedge} followed by the
inclusion $U_\Omega\subseteq U_\Gamma$, and the inclusion
$\Conf_m(\C)\subseteq U_{\Gamma-\{v,w\}}$ is surjective on fundamental
groups by Lemma~\ref{lem:filling}. Hence $\sigma_*$ maps
$P_{\Gamma-\{v,w\}}$ isomorphically onto the image $C'$ of $C$ in
$P_\Gamma$.
\end{proof}

\begin{example}
\label{ex:notbundle}
Let $\Gamma=C_4$ be the four-cycle with edges $12$, $23$, $34$, $41$, and
take the nonadjacent pair $\{v,w\}=\{1,3\}$. Forgetting the vertex $1$
gives the map $p_{\{2,3,4\}}\colon U_{C_4}\to U_{\Gamma-1}$, where
$\Gamma-1$ is the path $2$--$3$--$4$; in particular, the base contains the
points with $z_2=z_4$. The fiber over $(z_2,z_3,z_4)$ is
$\C\setminus\{z_2,z_4\}$, whose fundamental group is $F_2$ when
$z_2\ne z_4$ and $\Z$ when $z_2=z_4$. Since the base is connected and the
fibers are not homotopy equivalent, this map is not a fibration, although
its total space has a simple explicit description (Example~\ref{ex:C4}).
\end{example}

\section{Maximal cliques and torsion-freeness}
\label{sec:cliques}

Before we complete the proof of Theorem~\ref{thm:main}, we
deal with a basepoint issue. If $\gamma$ is a path in $U_\Gamma$ from
$x$ to $x'$, the change-of-basepoint isomorphisms induced by $\gamma$ and
by $p_S\circ\gamma$ intertwine $(p_S)_*$ at $x$ and at $x'$. Hence the
injectivity of $\rho_\Gamma$, and the isomorphism \eqref{eq:main-pullback},
do not depend on the basepoint. In the induction below we may therefore
use the basepoint of Section~\ref{sec:one-nonedge} adapted to the chosen
pair $v,w$, and apply the induction hypothesis to $\Gamma-v$ and
$\Gamma-w$ at the projected basepoints.

Each induced subgraph $\Gamma[S]$ determines a flat of $\A_\Gamma$, namely
the subspace $X_S\subseteq\C^V$ on which $z_i=z_j$ whenever $i$ and $j$
lie in the same connected component of $\Gamma[S]$. Since $\Gamma[S]$ is an
induced subgraph, the hyperplanes of $\A_\Gamma$ containing $X_S$ are
exactly the $H_e$ with $e\in E\Gamma[S]$, so the localization of
$\A_\Gamma$ at $X_S$ has complement $U_{\Gamma[S]}\times\C^{V\setminus S}$.
Thus $d_S$ is induced by the localization inclusion
$U_\Gamma\subseteq U_{\Gamma[S]}\times\C^{V\setminus S}$, followed by
forgetting the free coordinates. In particular, we have
the following; see \cite[\S\S4.2--4.3]{DSY}:

\begin{lemma}
\label{lem:retract}
For every $S\subseteq V$, there is a map
$r_S\colon U_{\Gamma[S]}\times\C^{V\setminus S}\to U_\Gamma$ such that
$\iota_S\circ r_S$ is homotopic to the identity, where
$\iota_S\colon U_\Gamma\hookrightarrow U_{\Gamma[S]}\times\C^{V\setminus S}$
is the localization inclusion. Consequently, $d_S$ is a split surjection, so that
$P_{\Gamma[S]}$ is a retract of $P_\Gamma$, and $\pi_k(U_{\Gamma[S]})$ is a
retract of $\pi_k(U_\Gamma)$ for every $k\ge2$.
\end{lemma}

\begin{proof}
The first assertion is \cite[Lem.~4.1]{DSY}, applied to the flat $X_S$.
The other assertions follow, since the projection
$U_{\Gamma[S]}\times\C^{V\setminus S}\to U_{\Gamma[S]}$ is a homotopy
equivalence, and since, by the remarks above, the splitting of $d_S$ does
not depend on the basepoint.
\end{proof}

For cliques $S$, the splitting of $d_S$ is also proved in
\cite[Thm.~4.2]{CohenFalk}; see also \cite[Prop.~4.7]{CohenFalk}.

\begin{proof}[Proof of Theorem~\ref{thm:main}\ref{t2}]
We argue by induction on $|V|$. If $\Gamma$ is complete, there is nothing
to prove: either $V=\varnothing$ and $P_\Gamma=1$, or $V$ is the unique
maximal clique and $\rho_\Gamma$ is the identity.

Otherwise, choose nonadjacent vertices $v,w$, and let $g\in P_\Gamma$ be
an element killed by every maximal-clique map. Each maximal clique $S$
of $\Gamma-v$ is a clique of $\Gamma$, and hence lies in a maximal clique
$T$ of $\Gamma$. The map $d_S\circ d_v$
factors as
\[
 P_\Gamma\xrightarrow{\: d_T\: }P_T\longrightarrow P_S,
\]
so that $d_S(d_vg)=1$. By the induction hypothesis for $\Gamma-v$, we get
$d_vg=1$, and similarly $d_wg=1$. Since the map
\eqref{eq:main-pullback} is injective, $g=1$.
\end{proof}

\begin{proof}[Proof of Theorem~\ref{thm:main}\ref{t3}]
By Lemma~\ref{lem:braids}, each $P_S$ in \eqref{eq:main-cliques} has a
chain of normal subgroups of length $|S|-1$ whose successive quotients are
free groups of finite rank. Concatenating these chains, we obtain such a
chain $1=\Pi_0\le\Pi_1\le\cdots\le\Pi_r=\Pi$ of normal subgroups of
$\Pi=\prod_{S\in\MC(\Gamma)}P_S$, with $r=\sum_{S\in\MC(\Gamma)}(|S|-1)$.
Write $G_i=\rho_\Gamma^{-1}(\Pi_i)$; each $G_i$ is normal in $P_\Gamma$,
and since $\rho_\Gamma$ is injective, $G_0=1$ and $\rho_\Gamma$ induces an
embedding of $G_i/G_{i-1}$ in the free group $\Pi_i/\Pi_{i-1}$. Hence each
$G_i/G_{i-1}$ is free, by the Nielsen--Schreier theorem.
\end{proof}

The free quotients $G_i/G_{i-1}$ in the proof above need not
be finitely generated; see Example~\ref{ex:polyfree}.

\begin{corollary}
\label{cor:projective}
The projectivized complement of a nonempty graphic arrangement, and each
of its decones, have torsion-free fundamental groups.
\end{corollary}

\begin{proof}
Choose an edge $e=\{i,j\}$, and put $\ell(z)=z_i-z_j$. Since $\ell$ does
not vanish on $U_\Gamma$, the map
\begin{equation}
\label{eq:decone}
 U_\Gamma\longrightarrow\C^*\times D_e,
 \qquad z\longmapsto\left(\ell(z),\frac{z}{\ell(z)}\right),
 \qquad D_e=\{z\in U_\Gamma:\ell(z)=1\},
\end{equation}
is a homeomorphism, with inverse $(\lambda,x)\mapsto\lambda x$. Each
$\C^*$-orbit in $U_\Gamma$ meets $D_e$ in exactly one point, so $D_e$ is
homeomorphic to the projectivized complement; it is also the complement 
of the decone of $\A_\Gamma$ determined by $e$. In particular,
$P_\Gamma\cong\Z\times\pi_1(D_e)$, so $\pi_1(D_e)$ is isomorphic to a
subgroup of the torsion-free group $P_\Gamma$.
\end{proof}

\begin{proof}[Proof of Corollary~\ref{cor:residual-intro}]
Pure braid groups are residually torsion-free nilpotent
\cite{FalkRandell88}, bi-orderable \cite{KimRolfsen}, and linear
\cite{Bigelow,Krammer}. Each of these properties passes to subgroups and
to finite direct products: for bi-orderability, use the lexicographic
order on the product, and for linearity, take block sums of faithful
representations over a common field. Theorem~\ref{thm:main}\ref{t2}
therefore gives properties~\ref{r1}, \ref{r3}, and~\ref{r4}. A finitely
generated residually torsion-free nilpotent group is residually finite,
because finitely generated nilpotent groups are residually finite; this
gives~\ref{r2}. Property~\ref{r5} is part of
Theorem~\ref{thm:main}\ref{t3}. Finally, the images under $\rho_\Gamma$ of
the generators $a_{ij}$, $\{i,j\}\in E\Gamma$, are explicit pure braids,
and the word problem in each $P_k$ is solvable (for instance, by Artin
combing), so the injectivity of $\rho_\Gamma$ solves the word problem in
$P_\Gamma$; this gives~\ref{r6}. The last assertion follows, since by the
proof of Corollary~\ref{cor:projective} the groups in question are
isomorphic to subgroups of $P_\Gamma$, and all six properties pass to
finitely generated subgroups.
\end{proof}

Let $\Cl(\Gamma)$ denote the poset of cliques of $\Gamma$, ordered by
inclusion, and regard $S\mapsto P_S$ as a diagram on $\Cl(\Gamma)$ via
the deletion maps $d_{S'}\colon P_S\to P_{S'}$ for $S'\subseteq S$. The
limit over the empty poset is the trivial group.

\begin{corollary}
\label{cor:limit}
For every finite simple graph $\Gamma$, the maps $d_S$ induce an
isomorphism
\[
 \lambda_\Gamma\colon P_\Gamma\xrightarrow{\ \cong\ }
 \lim_{S\in\Cl(\Gamma)}P_S .
\]
Equivalently, the image of $\rho_\Gamma$ consists of the tuples
$(g_S)\in\prod_{S\in\MC(\Gamma)}P_S$ such that
$d_{S\cap T}(g_S)=d_{S\cap T}(g_T)$ whenever $S\cap T\neq\varnothing$.
\end{corollary}

\begin{proof}
Write $L(\Gamma)$ for the limit; we argue by induction on $|V|$. If
$V=\varnothing$, both groups are trivial. If $\Gamma$ is complete and
nonempty, then $V$ is the largest element of $\Cl(\Gamma)$, so
$L(\Gamma)=P_V$ and $\lambda_\Gamma$ is the identity.

Otherwise, choose nonadjacent vertices $v,w$. No clique contains both, so
$\Cl(\Gamma)=\Cl(\Gamma-v)\cup\Cl(\Gamma-w)$ is the union of two
down-closed subposets whose intersection is $\Cl(\Gamma-\{v,w\})$. If
$S'\subseteq S$ in $\Cl(\Gamma)$, both lie in whichever of the two
subposets contains $S$. Hence a compatible family on $\Cl(\Gamma)$ is the
same as a pair of compatible families on $\Cl(\Gamma-v)$ and
$\Cl(\Gamma-w)$ that agree on $\Cl(\Gamma-\{v,w\})$; that is,
\[
 L(\Gamma)=L(\Gamma-v)\times_{L(\Gamma-\{v,w\})}L(\Gamma-w),
\]
with the restriction maps. Since $d_S$ factors through $d_v$ when
$v\notin S$, the composite of $\lambda_\Gamma$ with the restriction to
$\Cl(\Gamma-v)$ is $\lambda_{\Gamma-v}\circ d_v$, and similarly for $w$.
By the induction hypothesis, $\lambda_{\Gamma-v}$,
$\lambda_{\Gamma-w}$, and $\lambda_{\Gamma-\{v,w\}}$ are isomorphisms, so
$\lambda_\Gamma$ is identified with the map \eqref{eq:main-pullback},
which is an isomorphism by Theorem~\ref{thm:main}\ref{t1}.

For the second claim, note that a compatible family is determined
by its values on maximal cliques, since every clique lies in a maximal
one. A tuple $(g_S)$ indexed by maximal cliques extends to a compatible
family if and only if $d_{S'}(g_S)$ does not depend on the maximal clique
$S\supseteq S'$, that is, if and only if
$d_{S\cap T}(g_S)=d_{S\cap T}(g_T)$ whenever $S\cap T\neq\varnothing$.
\end{proof}

\begin{corollary}
\label{cor:separator}
Let $V=V_1\cup V_2$, where no edge of $\Gamma$ joins a vertex of
$V_1\setminus V_2$ to a vertex of $V_2\setminus V_1$, and write
$V_0=V_1\cap V_2$. Then the deletion maps induce an isomorphism
\[
 P_\Gamma\xrightarrow{\ \cong\ }
 P_{\Gamma[V_1]}\mathbin{\times_{P_{\Gamma[V_0]}}}P_{\Gamma[V_2]},
 \qquad g\longmapsto(d_{V_1}g,d_{V_2}g).
\]
\end{corollary}

\begin{proof}
A clique of $\Gamma$ cannot meet both $V_1\setminus V_2$ and
$V_2\setminus V_1$, and the cliques of $\Gamma$ contained in $V_i$ are
the cliques of $\Gamma[V_i]$. Hence
$\Cl(\Gamma)=\Cl(\Gamma[V_1])\cup\Cl(\Gamma[V_2])$ is the union of two
down-closed subposets whose intersection is $\Cl(\Gamma[V_0])$. As in the
proof of Corollary~\ref{cor:limit}, it follows that
\[
 L(\Gamma)=L(\Gamma[V_1])\times_{L(\Gamma[V_0])}L(\Gamma[V_2]).
\]
Since $\lambda_\Gamma$, $\lambda_{\Gamma[V_1]}$,
$\lambda_{\Gamma[V_2]}$, and $\lambda_{\Gamma[V_0]}$ are isomorphisms by
Corollary~\ref{cor:limit}, the claim follows.
\end{proof}

For nonadjacent $v,w$, the choice $V_1=V\setminus\{w\}$ and
$V_2=V\setminus\{v\}$ gives back Theorem~\ref{thm:main}\ref{t1}. If $V_0$
is a clique, then $\Gamma$ is the generalized parallel connection of
$\Gamma[V_1]$ and $\Gamma[V_2]$ along $V_0$, and
Corollary~\ref{cor:separator} recovers \cite[Prop.~4.4(i)]{CohenFalk},
where the pullback is obtained from modular fibrations. If
$V_0=\varnothing$, it reduces to the product decomposition
$P_\Gamma\cong P_{\Gamma[V_1]}\times P_{\Gamma[V_2]}$.

\begin{corollary}
\label{cor:product-cliques}
The map $\rho_\Gamma$ is an isomorphism if and only if any two distinct
maximal cliques of $\Gamma$ have at most one vertex in common.
\end{corollary}

\begin{proof}
If any two distinct maximal cliques $S$ and $T$ have at most one common
vertex, then $P_{S\cap T}=1$, so the compatibility conditions in
Corollary~\ref{cor:limit} are vacuous, and $\rho_\Gamma$ is onto.
Conversely, suppose that distinct maximal cliques $S$ and $T$ have
at least two common vertices. Then $P_{S\cap T}\ne1$, and since
$d_{S\cap T}\colon P_S\to P_{S\cap T}$ is onto, there is an element
$g_S\in P_S$ with $d_{S\cap T}(g_S)\ne1$. By Corollary~\ref{cor:limit}, the
tuple with entry $g_S$ at $S$ and trivial entries elsewhere is not in the
image of $\rho_\Gamma$.
\end{proof}

\begin{corollary}
\label{cor:triangle-free}
The group $P_\Gamma$ is abelian if and only if $\Gamma$ is triangle-free,
in which case
$P_\Gamma\cong\Z^{|E\Gamma|}$.
\end{corollary}

\begin{proof}
If $\Gamma$ contains a triangle $S$, then the nonabelian group
$P_S\cong P_3$ is a retract of $P_\Gamma$, by Lemma~\ref{lem:retract}. If
$\Gamma$ is triangle-free, its maximal cliques are its edges and its
isolated vertices, any two of which have at most one common vertex, so
Corollary~\ref{cor:product-cliques} gives an isomorphism
\[
 P_\Gamma\xrightarrow{\ \cong\ }\prod_{e\in E\Gamma}P_2\cong\Z^{|E\Gamma|}.
\]
The coordinate indexed by $e=\{i,j\}$ is the winding number of $z_i-z_j$
about $0$.
\end{proof}

\begin{remark}
\label{rem:rfrp}
Wu and Ye \cite[Thm.~A]{WuYe} have announced a proof that pure braid
groups are RFR$p$ for every prime $p$. Since the class of RFR$p$ groups
is closed under passing to finitely generated subgroups and taking finite
direct products \cite[Thm.~4.3]{KoberdaSuciu},
Theorem~\ref{thm:main}\ref{t2} would then show that $P_\Gamma$ is
RFR$p$ for every prime $p$, and in particular RFRS. By
\cite[Cor.~3.6]{KoberdaSuciu}, a consequence of a theorem of Rhemtulla,
this would give a second proof of the bi-orderability of $P_\Gamma$.
For $K_4$-free $\Gamma$, the RFR$p$ property
already follows from \cite[Thm.~5.5]{CohenFalk} and
\cite[Prop.~1.1 and Thm.~4.3]{KoberdaSuciu}.
\end{remark}

\begin{example}
\label{ex:C4}
For the four-cycle $C_4$ with edges $12$, $23$, $34$, $41$,
Corollary~\ref{cor:triangle-free} gives $P_{C_4}\cong\Z^4$. On the other
hand, the coordinates $t=z_4$, $a=z_1-z_4\ne0$, $\xi=(z_2-z_4)/a$, and
$\eta=(z_3-z_4)/a$ give a homeomorphism
\[
 U_{C_4}\cong\C\times\C^*\times L,
 \qquad
 L=\{(\xi,\eta)\in\C^2:\xi\ne1,\ \eta\ne0,\ \xi\ne\eta\},
\]
and $\pi_2(L)\ne0$, by the proof of Proposition~\ref{prop:aspherical}
below (with $k=4$). Thus, already in this case, the torsion-freeness of
$P_\Gamma$ does not come from asphericity of $U_\Gamma$.
\end{example}

\begin{proposition}
\label{prop:aspherical}
The complement $U_\Gamma$ is aspherical if and only if $\Gamma$ is
chordal.
\end{proposition}

\begin{proof}
If $\Gamma$ is chordal, then $\A_\Gamma$ is fiber-type, and $U_\Gamma$ is
aspherical; see \cite[Rem.~4.6]{CohenFalk} and the references therein.
Otherwise, $\Gamma$ has an induced cycle of length $k\ge4$, say on the
vertex set $S=\{1,\ldots,k\}$, with edges $\{i,i+1\}$ for $1\le i<k$ and
$\{k,1\}$. By Lemma~\ref{lem:retract}, it suffices to show that
$U_{\Gamma[S]}=U_{C_k}$ is not aspherical. As in Example~\ref{ex:C4}, the
coordinates
\[
 t=z_k,\qquad a=z_1-z_k,\qquad \xi_i=\frac{z_i-z_k}{a}\quad(2\le i\le k-1)
\]
give a homeomorphism $U_{C_k}\cong\C\times\C^*\times L_k$, where
$L_k\subseteq\C^{k-2}$ is the complement of the $k-1$ affine hyperplanes
\[
 \xi_2=1,\qquad \xi_i=\xi_{i+1}\quad(2\le i\le k-2),\qquad \xi_{k-1}=0.
\]
Any $k-2$ of their defining equations have linearly independent linear
parts, and all $k-1$ of them together have no common solution, so these
hyperplanes are in general position. By \cite{Hattori}, $L_k$ has the
homotopy type of the $(k-2)$-skeleton of the $(k-1)$-torus, whose
universal cover is the $(k-2)$-skeleton of the standard cubulation of
$\mathbb{R}^{k-1}$. This universal cover is $(k-3)$-connected, and the
boundary of a $(k-1)$-dimensional cube is a nonzero class in its homology
in degree $k-2$. Since $k-2\ge2$, the Hurewicz theorem gives
$\pi_{k-2}(L_k)\ne0$, and so $U_{C_k}$ is not aspherical.
\end{proof}

For hypersolvable graphs, which include the chordal and the triangle-free
ones, Proposition~\ref{prop:aspherical} also follows from
\cite[Thm.~1.4(1) and \S6]{PapadimaSuciu02}, which rely on
\cite[Thm.~D]{JP98}. The wheel $W_4$ is not hypersolvable
\cite[Ex.~3.41]{Arrangements}; this also follows from
Example~\ref{ex:polyfree}\ref{pf3}, since the groups of hypersolvable
arrangements are of type $\mathrm{F}$ \cite[Thm.~4.8]{PapadimaSuciu02}.
For $K_4$-free graphs whose incidence graph of edges and triangles
contains a cycle, Cohen and Falk deduce that $U_\Gamma$ is not aspherical
from the finiteness properties of $P_\Gamma$ \cite[Cor.~6.6]{CohenFalk}.
The chain in Theorem~\ref{thm:main}\ref{t3} also bounds the
cohomological dimension of~$P_\Gamma$.

\begin{corollary}
\label{cor:cd}
For every finite simple graph $\Gamma$,
\[
 \rank\A_\Gamma\le\cd P_\Gamma\le \sum_{S\in\MC(\Gamma)}\bigl(|S|-1\bigr),
\]
where $\rank\A_\Gamma=|V|-c(\Gamma)$, and $c(\Gamma)$ is the
number of connected components of $\Gamma$. In particular, $P_\Gamma$ has
finite cohomological dimension.
\end{corollary}

\begin{proof}
Free groups have cohomological dimension at most one, and cohomological
dimension is subadditive in group extensions \cite[\S VIII.2]{Brown}, so
the chain in Theorem~\ref{thm:main}\ref{t3} gives the upper bound.

For the lower bound, put $r=\rank\A_\Gamma$, the
codimension of the intersection of the hyperplanes of $\A_\Gamma$. By
\cite{OrlikSolomon}, the ring $H^*(U_\Gamma;\Z)$ is generated in degree
one, and $H^r(U_\Gamma;\Z)\neq0$. A classifying map
$U_\Gamma\to K(P_\Gamma,1)$ induces an isomorphism on $H^1$, hence a
surjection $H^*(P_\Gamma;\Z)\to H^*(U_\Gamma;\Z)$, so
$H^r(P_\Gamma;\Z)\neq0$.
\end{proof}

\begin{remark}
\label{rem:cd}
Both bounds in Corollary~\ref{cor:cd} are sharp. The upper bound is
attained if no two maximal cliques of $\Gamma$ share an edge: then
$P_\Gamma\cong\prod_{S\in\MC(\Gamma)}P_S$ by
Corollary~\ref{cor:product-cliques}, the product of the configuration
spaces $\Conf_{|S|}(\C)$ is a classifying space for this group, and its
integral cohomology in degree $\sum_S(|S|-1)$ is nonzero by the
K\"unneth formula, since $H^{k-1}(\Conf_k(\C);\Z)\ne0$ for $k\ge1$, as in
the proof of Corollary~\ref{cor:cd}. This applies, for instance, to
triangle-free graphs, for which $P_\Gamma\cong\Z^{|E\Gamma|}$. The lower
bound is attained if $\Gamma$ is chordal: then $\A_\Gamma$ is fiber-type,
and the corresponding fibrations exhibit $P_\Gamma$ as an iterated
semidirect product of $\rank\A_\Gamma$ free groups of finite rank
\cite{FalkRandell85}, so that $\cd P_\Gamma\le\rank\A_\Gamma$. For
instance, $\Omega=K_{m+2}\setminus\{vw\}$ is chordal, so
$\cd P_\Omega=m+1$, which is less than the upper bound $2m$ if $m\ge2$.
For the four-cycle the lower bound is not
attained, since $\rank\A_{C_4}=3$ whereas $P_{C_4}\cong\Z^4$. By the proof
of Corollary~\ref{cor:projective}, we have
$P_\Gamma\cong\Z\times\pi_1(D_e)$. Hence the upper bound also holds for
the fundamental groups of the projectivized complement and of the decones
of $\A_\Gamma$, while the lower bound holds with $\rank\A_\Gamma-1$ in
place of $\rank\A_\Gamma$.

The graphic braid group $B_\Gamma$ may have torsion
\cite[Ex.~7.6]{CohenFalk}; by Corollary~\ref{cor:cd}, it is virtually
torsion-free, with $\vcd B_\Gamma=\cd P_\Gamma<\infty$
\cite[\S VIII.11]{Brown}.
\end{remark}

\begin{corollary}
\label{cor:fjc}
The groups $P_\Gamma$ and $B_\Gamma$, and the fundamental groups of the
projectivized complement and of the decones of $\A_\Gamma$, satisfy the
$K$- and $L$-theoretic Farrell--Jones conjecture with finite wreath
products and coefficients in an additive category.
\end{corollary}

\begin{proof}
By Theorem~\ref{thm:main}\ref{t3}, the group $P_\Gamma$ is normally
poly-free, so it satisfies the conjecture by \cite[Thm.~A]{BKW}. The
conjecture passes to subgroups and to overgroups of finite index
\cite[Thm.~1.1(1)]{BKW}, so it also holds for $B_\Gamma$ and, by the
proof of Corollary~\ref{cor:projective}, for the other groups.
\end{proof}

\begin{example}[Poly-free versus poly-(finitely generated free)]
\label{ex:polyfree}
The groups $P_\Gamma$ illustrate the difference between the two
properties.
\begin{enumerate}[label=\textup{(\alph*)}]
\item \label{pf1}
If $\Gamma$ is chordal, then $P_\Gamma$ is an iterated semidirect product
of free groups of finite rank, hence poly-(finitely generated free), and
$U_\Gamma$ is a classifying space for it
(Proposition~\ref{prop:aspherical}).
\item \label{pf2}
If no two maximal cliques of $\Gamma$ share an edge, then
$P_\Gamma\cong\prod_{S\in\MC(\Gamma)}P_S$ by
Corollary~\ref{cor:product-cliques}, so $P_\Gamma$ is again
poly-(finitely generated free), with the product of the configuration
spaces $\Conf_{|S|}(\C)$ as a classifying space of finite CW type. This includes
graphs that are not chordal, such as the cycles $C_n$ with $n\ge4$, for
which $P_{C_n}\cong\Z^n$, while $U_{C_n}$ is not aspherical, by
Proposition~\ref{prop:aspherical}. Thus, whether $P_\Gamma$ is
poly-(finitely generated free) is not decided by the asphericity of
$U_\Gamma$.
\item \label{pf3}
Let $\Gamma=W_4$ be the wheel with hub $0$ and rim the four-cycle
$1$--$2$--$3$--$4$--$1$, with rim indices taken mod~$4$. Its maximal
cliques are the triangles $T_i=\{0,i,i+1\}$, with
$T_i\cap T_{i+1}=\{0,i+1\}$ and $T_i\cap T_{i+2}=\{0\}$.
Write $P_{T_i}=U_i\times\langle\delta_i\rangle$,
where $U_i=\ker(P_{T_i}\to P_{\{i,i+1\}})$ is free on the meridians
$a_{0i}$ and $a_{0,i+1}$, and $\delta_i$ is the full twist. For
$j\in\{i,i+1\}$, the deletion map $P_{T_i}\to P_{\{0,j\}}=\Z$ sends
$u\delta_i^k$ to $\epsilon_j(u)+k$, where $\epsilon_j(u)$ is the exponent sum
of $a_{0j}$ in $u$. By Corollary~\ref{cor:limit}, $P_\Gamma$ is the group
of tuples $(u_i\delta_i^{k_i})_i$ with
$\epsilon_{i+1}(u_i)+k_i=\epsilon_{i+1}(u_{i+1})+k_{i+1}$ for all $i$.
Summing these conditions shows that $(u_i)_i$ occurs in such a tuple if
and only if $\chi(u)=\sum_i(\epsilon_{i+1}-\epsilon_i)(u_i)=0$; the tuple
is then unique up to multiplication by the central element $(\delta_i)_i$,
and normalizing $k_1=0$ gives a homomorphic section. Hence
$P_\Gamma\cong\Z\times\ker\chi$. After replacing each $a_{0i}$ by its
inverse in $U_i$, the map $\chi\colon U_1\times\cdots\times U_4\cong
F_2^4\to\Z$ sends every basis element to $1$, so $\ker\chi$ is the
Stallings--Bieri group, which is of type $\mathrm{FP}_3$ but not of type
$\mathrm{FP}_4$ \cite[Ex.~6.3(1)]{BestvinaBrady}. Since retracts of
groups of type $\mathrm{FP}_4$ are again of type $\mathrm{FP}_4$, the
group $P_\Gamma$ is not of type $\mathrm{FP}_4$; in particular, it has no
finite classifying space, although $\cd P_\Gamma<\infty$ by
Corollary~\ref{cor:cd}. Hence $P_\Gamma$ is normally poly-free, by
Theorem~\ref{thm:main}\ref{t3}, but not poly-(finitely generated free),
and some of the free quotients $G_i/G_{i-1}$ in the proof of
Theorem~\ref{thm:main}\ref{t3} are infinitely generated. By
Lemma~\ref{lem:retract}, the same holds for every graph containing $W_4$
as an induced subgraph.
\end{enumerate}
\end{example}

\section{The lower central series}
\label{sec:lcs}

In this section we prove Theorem~\ref{thm:intro-lcs}: parts~\ref{l1}
and~\ref{l2} are Theorem~\ref{thm:gr-pullback}\ref{g1} and~\ref{g3},
part~\ref{l3} is Corollary~\ref{cor:lcs-formula}, and part~\ref{l4} is
Theorem~\ref{thm:holonomy}\ref{h3}.

\subsection{Almost-direct products and LCS quotients}
\label{subsec:almost-direct}

For a group $G$, let $\gamma_1G=G$ and $\gamma_{k+1}G=[\gamma_kG,G]$ be
its lower central series, and let
$\gr(G)=\bigoplus_{k\ge1}\gr_k(G)$, where
$\gr_k(G)=\gamma_kG/\gamma_{k+1}G$, be the associated graded Lie ring,
with bracket induced by the group commutator. If $G$ is finitely
generated, each $\gr_k(G)$ is a finitely generated abelian group, and we
write $\phi_k(G)$ for its rank. A split extension $G=K\rtimes Q$ is an
\emph{almost-direct product} if $Q$ acts trivially on $H_1(K;\Z)$.

\begin{lemma}
\label{lem:almost-direct}
Let $G=K\rtimes Q$ be an almost-direct product. Then
$\gamma_kG=\gamma_kK\rtimes\gamma_kQ$ and $K\cap\gamma_kG=\gamma_kK$
for all $k\ge1$. Consequently, the inclusion of $K$ and the projection onto
$Q$ induce split exact sequences of abelian groups
\[
 0\longrightarrow\gr_k(K)\longrightarrow\gr_k(G)
 \longrightarrow\gr_k(Q)\longrightarrow0,
\]
and $\gr(K)$ is an ideal of $\gr(G)$ with quotient $\gr(Q)$.
\end{lemma}

\begin{proof}
This is due to Falk and Randell: the inclusions
$[\gamma_iK,\gamma_jQ]\subseteq\gamma_{i+j}K$ used below are
\cite[Lem.~3.4]{FalkRandell85}, the decomposition of $\gamma_kG$ is
established on p.~85 of \cite{FalkRandell85}, and the split exact
sequences are \cite[Thm.~3.1]{FalkRandell85}. A different proof is given in
\cite{DarneSuciu}. For the reader's convenience, we sketch the argument.
Since $Q$ acts trivially on $H_1(K;\Z)$, we have
$[K,Q]\subseteq\gamma_2K$. The subgroups $\gamma_iK$ are characteristic in
$K$, hence normal in $G$, and repeated application of the three subgroup
lemma yields $[\gamma_iK,\gamma_jQ]\subseteq\gamma_{i+j}K$ for all
$i,j\ge1$. In particular, $H_k=\gamma_kK\cdot\gamma_kQ$ is a normal
subgroup of $G$, since $[K,\gamma_kQ]\subseteq\gamma_{k+1}K$, and
$[H_k,G]\subseteq H_{k+1}$. By induction on $k$, this gives
$\gamma_kG\subseteq H_k$, and the reverse inclusion is clear. The equality
$K\cap\gamma_kG=\gamma_kK$ follows from the uniqueness of
semidirect-product coordinates, and the remaining assertions follow, with
the splittings induced by the section $Q\to G$.
\end{proof}

\begin{lemma}
\label{lem:trivial-H1}
Let $v,w$ be nonadjacent vertices of $\Gamma$. In the decomposition
\eqref{eq:gamma-sdp}, the group $C'$ acts trivially on $H_1(A';\Z)$ and
on $H_1(B';\Z)$. Hence the decompositions
\[
 P_\Gamma\cong(A'\times B')\rtimes C',\qquad
 P_{\Gamma-w}\cong A'\rtimes C',\qquad
 P_{\Gamma-v}\cong B'\rtimes C'
\]
are almost-direct products.
\end{lemma}

\begin{proof}
The group $H_1(A;\Z)$ is free abelian on the classes of small loops
around the punctures $q_1,\ldots,q_m$ of the fiber
$\C\setminus\{q_1,\ldots,q_m\}$. The action of $C=P_m$ on $A$ is induced
by the monodromy of the bundle in Proposition~\ref{prop:one-nonedge},
which fixes each puncture, and so carries each $a_{iv}$ to a conjugate of
itself. Hence $C$ acts trivially on $H_1(A;\Z)$. Since $A'=A/N_A$, the
group $H_1(A';\Z)$ is a quotient of $H_1(A;\Z)$, compatibly with the actions, so $C$, 
and hence $C'$, acts trivially on $H_1(A';\Z)$. The same argument applies to $B'$,
and $H_1(A'\times B';\Z)=H_1(A';\Z)\oplus H_1(B';\Z)$.
\end{proof}

\begin{theorem}
\label{thm:gr-pullback}
Let $\Gamma$ be a finite simple graph.
\begin{enumerate}[label=\textup{(\roman*)}]
\item \label{g1}
If $v,w$ are nonadjacent vertices, the maps $d_v$ and $d_w$ induce an
isomorphism of graded Lie rings
\[
 \gr(P_\Gamma)\xrightarrow{\ \cong\ }
 \gr(P_{\Gamma-v})\times_{\gr(P_{\Gamma-\{v,w\}})}\gr(P_{\Gamma-w}).
\]
\item \label{g2}
The maps $d_S$ induce an isomorphism of graded Lie rings
$\gr(P_\Gamma)\cong\lim_{S\in\Cl(\Gamma)}\gr(P_S)$. In particular,
$\gr(P_\Gamma)$ embeds in $\prod_{S\in\MC(\Gamma)}\gr(P_S)$.
\item \label{g3}
Each $\gr_k(P_\Gamma)$ is a finitely generated free abelian group.
\end{enumerate}
\end{theorem}

\begin{proof}
\ref{g1} By Lemmas~\ref{lem:almost-direct} and~\ref{lem:trivial-H1},
together with $\gamma_k(A'\times B')=\gamma_kA'\times\gamma_kB'$, we have
\[
 \gamma_kP_\Gamma=(\gamma_kA'\times\gamma_kB')\rtimes\gamma_kC',\qquad
 \gamma_kP_{\Gamma-w}=\gamma_kA'\rtimes\gamma_kC',\qquad
 \gamma_kP_{\Gamma-v}=\gamma_kB'\rtimes\gamma_kC',
\]
in the coordinates of \eqref{eq:gamma-sdp}--\eqref{eq:w-side-identify}.
Hence
\begin{gather*}
 \gr_k(P_\Gamma)\cong\gr_k(A')\oplus\gr_k(B')\oplus\gr_k(C'),\\
 \gr_k(P_{\Gamma-w})\cong\gr_k(A')\oplus\gr_k(C'),\qquad
 \gr_k(P_{\Gamma-v})\cong\gr_k(B')\oplus\gr_k(C'),
\end{gather*}
and $\gr_k(P_{\Gamma-\{v,w\}})=\gr_k(C')$. As in the proof of
Theorem~\ref{thm:main}\ref{t1}, the maps induced by $d_v$ and $d_w$
become the projections $(a,b,c)\mapsto(b,c)$ and $(a,b,c)\mapsto(a,c)$,
so the canonical map to the fiber product is bijective in each degree.
Since this map is induced by group homomorphisms, it is a map of graded Lie
rings.

\ref{g2} This follows from \ref{g1} by the argument in the proof of
Corollary~\ref{cor:limit}, with $\gr(P_S)$ in place of $P_S$.

\ref{g3} By \eqref{eq:fn-sequence} and Lemma~\ref{lem:almost-direct},
applied inductively to the almost-direct products $P_{m+1}=F_m\rtimes P_m$
(the action of $P_m$ on $H_1(F_m;\Z)$ is trivial by the argument in the
proof of Lemma~\ref{lem:trivial-H1}), each $\gr_k(P_n)$ is a direct sum of
the groups $\gr_k(F_j)$, $1\le j\le n-1$, which are finitely generated and
free abelian \cite{MagnusKarrassSolitar}. By \ref{g2}, $\gr_k(P_\Gamma)$
is isomorphic to a subgroup of a finite direct sum of such groups.
\end{proof}

As an application, we obtain a new proof of the graphic LCS formula,
conjectured by Schenck and Suciu \cite[Conj.~6.16]{SchenckSuciu} and
proved by Lima-Filho and Schenck \cite[Thm.~1.2]{LimaFilhoSchenck}.

\begin{corollary}
\label{cor:lcs-formula}
Let $\Gamma$ be a finite simple graph with $\ell$ vertices, and let
$\kappa_s$ be the number of complete subgraphs of $\Gamma$ on $s+1$
vertices. Then
\begin{equation}
\label{eq:lcs-formula}
 \prod_{k\ge1}(1-t^k)^{\phi_k(P_\Gamma)}
 =\prod_{j=1}^{\ell-1}(1-jt)^{e_j},
 \qquad
 e_j=\sum_{s=j}^{\ell-1}(-1)^{s-j}\binom{s}{j}\kappa_s.
\end{equation}
\end{corollary}

\begin{proof}
Let $\Phi_\Gamma(t)$ denote the left side of \eqref{eq:lcs-formula}, a power
series with constant term $1$. By Theorem~\ref{thm:gr-pullback}\ref{g1},
$\phi_k(P_\Gamma)+\phi_k(P_{\Gamma-\{v,w\}})
=\phi_k(P_{\Gamma-v})+\phi_k(P_{\Gamma-w})$ for nonadjacent $v,w$, that
is,
\begin{equation}
\label{eq:U-inclusion-exclusion}
 \Phi_\Gamma\cdot\Phi_{\Gamma-\{v,w\}}=\Phi_{\Gamma-v}\cdot\Phi_{\Gamma-w}.
\end{equation}
For the complete graph, the proof of
Theorem~\ref{thm:gr-pullback}\ref{g3} gives
$\phi_k(P_n)=\sum_{j=1}^{n-1}\phi_k(F_j)$, and Witt's formula
$\prod_{k\ge1}(1-t^k)^{\phi_k(F_j)}=1-jt$ (see \cite{MagnusKarrassSolitar})
yields Kohno's formula $\Phi_{K_n}=\prod_{j=1}^{n-1}(1-jt)$; see
\cite{Kohno85} and \cite[Thm.~4.1]{FalkRandell85}.

Define power series $h_s$, $s\ge0$, by binomial inversion,
\[
 h_s=\prod_{n=0}^{s}\Phi_{K_n}^{(-1)^{s-n}\binom{s}{n}},
 \qquad\text{so that}\qquad
 \Phi_{K_n}=\prod_{s=0}^{n}h_s^{\binom{n}{s}}\quad\text{for all }n\ge0.
\]
We claim that $\Phi_\Gamma=\prod_{S}h_{|S|}$, the product taken over all
subsets $S\subseteq V$ that are empty or cliques. This holds for complete
graphs by construction. If $v,w$ are nonadjacent, then the family of
cliques of $\Gamma$, together with $\varnothing$, is the union of the
corresponding families for $\Gamma-v$ and $\Gamma-w$, with intersection
the family for $\Gamma-\{v,w\}$. Hence the right side also satisfies
\eqref{eq:U-inclusion-exclusion}, and the claim follows by induction on
$|V|$. Since $h_0=\Phi_{K_0}=1$, and $\Gamma$ has $\kappa_{s-1}$ cliques
with $s$ vertices, we
obtain $\Phi_\Gamma=\prod_{s\ge1}h_s^{\kappa_{s-1}}$.

Finally, by Kohno's formula the exponent of $1-jt$ in $h_s$ is
\[
 \sum_{n=j+1}^{s}(-1)^{s-n}\binom{s}{n}=(-1)^{s-j-1}\binom{s-1}{j},
\]
where we used the identity $\sum_{n=0}^{j}(-1)^n\binom{s}{n}
=(-1)^j\binom{s-1}{j}$ for $s\ge1$. Therefore
\[
 \Phi_\Gamma=\prod_{j\ge1}(1-jt)^{\sum_{s}(-1)^{s-j-1}\binom{s-1}{j}\kappa_{s-1}},
\]
which is \eqref{eq:lcs-formula} after the substitution $s\mapsto s+1$.
\end{proof}

\begin{remark}
\label{rem:lcs}
Schenck and Suciu verified \eqref{eq:lcs-formula} in degrees $k\le3$,
in degree $4$ for $K_4$-free graphs, and for chordal graphs
\cite[Cor.~6.6, Thm.~6.13, and Rem.~6.18]{SchenckSuciu}. In additive
form, the proof above shows that
$\phi_k(P_\Gamma)=\sum_S\psi_k(|S|)$, the sum over all cliques $S$ of
$\Gamma$, where $\psi_k(s)$ is the $(s-1)$-st finite difference at $0$ of
the function $j\mapsto\phi_k(F_j)$. Since this function is a polynomial of
degree $k$, $\phi_k(P_\Gamma)$ depends only on the numbers of cliques with
at most $k+1$ vertices. For $K_4$-free graphs it
reduces to $\phi_k(P_\Gamma)=\kappa_2\,\phi_k(F_2)$ for $k\ge2$, in
accordance with the decomposability of these arrangements
\cite[Prop.~7.1]{PapadimaSuciu06}. For every arrangement $\A$, the ranks
$\phi_k(G(\A))$ are determined by the poset $L_{\le2}(\A)$ of flats of
codimension at most two, by formality, as observed by Falk
\cite{Falk88}. For graphic arrangements, the LCS quotients themselves,
which are torsion-free by Theorem~\ref{thm:gr-pullback}\ref{g3}, are
determined by $L_{\le2}(\A_\Gamma)$, in contrast with the general case
recalled in the introduction; in fact, by
Theorem~\ref{thm:holonomy}\ref{h3} below, so is the graded Lie ring
$\gr(P_\Gamma)\cong\hol_\Z(\A_\Gamma)$.
\end{remark}

\subsection{The integral holonomy Lie ring}
\label{subsec:holonomy}

Let $G$ be a finitely generated group with torsion-free abelianization.
The holonomy Lie algebra of $G$ was introduced by Chen
\cite[\S3.4]{Chen73}
over a field of characteristic zero; over $\Q$, it is the quotient of the
free Lie algebra on
$H_1(G;\Q)$ by the ideal generated by the image of the dual of the
cup product $H^1(G;\Q)\wedge H^1(G;\Q)\to H^2(G;\Q)$.
Its integral form $\hol(G)$, defined in the same way over $\Z$, comes with
a natural epimorphism of graded Lie rings
\[
 \Psi_G\colon\hol(G)\longrightarrow\gr(G),
\]
extending the identification $H_1(G;\Z)=\gr_1(G)$; this theory was
developed by Markl and Papadima \cite[Prop.~5.1]{Markl-Papadima} and
Papadima and Suciu \cite[\S5]{PapadimaSuciu04}, building on earlier work
of Sullivan \cite{Sullivan77} and Lambe \cite{Lambe86}. We refer to
\cite{SuciuWang} for a survey of the Lie algebras attached to a group, and
of their history. If $G$ is $1$-formal, then $\Psi_G\otimes\Q$ is an
isomorphism, by Sullivan \cite{Sullivan77}; if, moreover, $\hol(G)$ is
torsion-free, then $\Psi_G$ is an isomorphism over $\Z$
\cite[\S1.5]{PapadimaSuciu04}.

Now let $\A$ be a finite arrangement of hyperplanes, and write
$\hol_\Z(\A)=\hol(G(\A))$ and $\Psi_\A=\Psi_{G(\A)}$. Since the
cohomology ring of $M(\A)$ is the Orlik--Solomon algebra, $\hol_\Z(\A)$
has Kohno's presentation \cite[Prop.~2.1]{Kohno83}: it is the quotient of the free
Lie ring on generators $x_H$, $H\in\A$, by the ideal generated by the
elements
\begin{equation}
\label{eq:holonomy-rel}
 \Big[x_H,\sum_{K\in\A,\,K\supseteq X}x_K\Big],
\end{equation}
where $X$ runs through the flats of codimension two and $H\supseteq X$;
this presentation holds over $\Z$ \cite[\S11]{PapadimaSuciu04}.
The map $\Psi_\A$ sends $x_H$ to the class of a meridian about
$H$. Arrangement complements are formal \cite{Brieskorn73}, so
$\Psi_\A\otimes\Q$ is an isomorphism, and $\Psi_\A$ is an
isomorphism over $\Z$ in degrees at most three
\cite[Thm.~7.3]{Porter-Suciu-ejm20}. We write
$\hol_\Z(\Gamma)=\hol_\Z(\A_\Gamma)$, which has the presentation
\cite[(7.1)]{PapadimaSuciu06}, and $\frt(S)=\hol_\Z(\A_{K_S})$ for a
finite set $S$.

\begin{lemma}
\label{lem:holonomy-deletion}
For $H\in\A$, the inclusion $M(\A)\subseteq M(\A\setminus\{H\})$ induces
an isomorphism from the quotient of $\hol_\Z(\A)$ by the ideal generated
by $x_H$ onto $\hol_\Z(\A\setminus\{H\})$, compatible with the maps $\Psi$.
\end{lemma}

\begin{proof}
Every flat of codimension two of $\A\setminus\{H\}$ is a flat of
codimension two of $\A$, and the hyperplanes of $\A\setminus\{H\}$
containing it are those of $\A$, with $H$ removed. Setting $x_H=0$ in the
relations \eqref{eq:holonomy-rel} for $\A$ therefore yields the relations
for $\A\setminus\{H\}$, together with relations that become trivial
(those of the form $[x_H,\cdot]$, and $[x_K,x_K]$ when $X$ lies on only
$H$ and $K$). Compatibility with $\Psi$ follows from the naturality of
meridians.
\end{proof}

\begin{lemma}
\label{lem:drinfeld-kohno}
Let $Q$ be a finite set and $v\notin Q$. The ideal of $\frt(Q\cup\{v\})$
generated by the elements $x_{iv}$, $i\in Q$, is the free Lie ring $L_v$
on these elements, and $\frt(Q\cup\{v\})\cong L_v\rtimes\frt(Q)$,
where $x_{ij}$ acts on $L_v$ by the derivation $D_{ij}$ given by
\[
 D_{ij}(x_{kv})=0\ \ (k\notin\{i,j\}),\qquad
 D_{ij}(x_{iv})=[x_{iv},x_{jv}],\qquad
 D_{ij}(x_{jv})=[x_{jv},x_{iv}].
\]
In particular, each graded piece of $\frt(S)$ is a finitely generated
free abelian group.
\end{lemma}

\begin{proof}
Over $\Q$, this decomposition is due to Kohno \cite{Kohno85}; since we need
it over $\Z$, we include the argument.
The flats of codimension two of $\A_{K_{Q\cup\{v\}}}$ correspond to the
triangles and to the pairs of disjoint edges of $K_{Q\cup\{v\}}$. The
relations \eqref{eq:holonomy-rel} involving the generators $x_{kv}$ are
$[x_{ij},x_{kv}]=0$ for $k\notin\{i,j\}$, and, for each triangle
$\{i,j,v\}$, the relations $[x_{iv},x_{ij}+x_{jv}]=0$ and
$[x_{ij},x_{iv}+x_{jv}]=0$, which are equivalent to
$[x_{ij},x_{iv}]=D_{ij}(x_{iv})$ and $[x_{ij},x_{jv}]=D_{ij}(x_{jv})$; the
third relation, $[x_{jv},x_{ij}+x_{iv}]=0$, is a consequence of these two,
since the sum of the three relations is
$[x_{ij}+x_{iv}+x_{jv},\,x_{ij}+x_{iv}+x_{jv}]=0$. No
relation involves the generators $x_{kv}$ alone. Thus
$\frt(Q\cup\{v\})$ is presented by the generators and relations of
$\frt(Q)$, the free generators $x_{kv}$, and the relations
$[x_{ij},a]=D_{ij}(a)$ for $a=x_{kv}$. A direct computation in the free
Lie ring, with integer coefficients, shows that the derivations $D_{ij}$
satisfy the defining relations of $\frt(Q)$, so that $L_v\rtimes\frt(Q)$
is defined; it has the same presentation, and the first two assertions
follow. The last one follows by induction on $|S|$, since the graded
pieces of a free Lie ring on finitely many generators are finitely
generated free abelian groups \cite{MagnusKarrassSolitar}.
\end{proof}

The proof of Lemma~\ref{lem:quotient} applies verbatim to Lie rings: if a
Lie ring $\mathfrak{c}$ acts by derivations on Lie rings $\mathfrak{a}$
and $\mathfrak{b}$, and $T_{\mathfrak a}\subseteq\mathfrak a$,
$T_{\mathfrak b}\subseteq\mathfrak b$, $T_{\mathfrak c}\subseteq\mathfrak c$,
then the quotient of $(\mathfrak a\oplus\mathfrak b)\rtimes\mathfrak c$ by
the ideal generated by $T_{\mathfrak a}\cup T_{\mathfrak b}\cup
T_{\mathfrak c}$ is $(\mathfrak a'\oplus\mathfrak b')\rtimes\mathfrak c'$.
Here $\mathfrak c'=\mathfrak c/N_{\mathfrak c}$, with $N_{\mathfrak c}$
the ideal generated by $T_{\mathfrak c}$, and
$\mathfrak a'=\mathfrak a/N_{\mathfrak a}$, with $N_{\mathfrak a}$ the
ideal generated by the images of $T_{\mathfrak a}$ under iterated
derivations from $\mathfrak c$, together with $N_{\mathfrak c}\cdot
\mathfrak a$; similarly for $\mathfrak b'$. The two side quotients are
$\mathfrak a'\rtimes\mathfrak c'$ and $\mathfrak b'\rtimes\mathfrak c'$,
and the full quotient is their fiber product over $\mathfrak c'$.

\begin{theorem}
\label{thm:holonomy}
Let $\Gamma$ be a finite simple graph.
\begin{enumerate}[label=\textup{(\roman*)}]
\item \label{h1}
If $v,w$ are nonadjacent vertices, the maps induced by forgetting $v$
and $w$ give an isomorphism of graded Lie rings
\[
 \hol_\Z(\Gamma)\xrightarrow{\ \cong\ }
 \hol_\Z(\Gamma-v)\times_{\hol_\Z(\Gamma-\{v,w\})}\hol_\Z(\Gamma-w).
\]
\item \label{h2}
$\hol_\Z(\Gamma)\cong\lim_{S\in\Cl(\Gamma)}\frt(S)$, and each
graded piece of $\hol_\Z(\Gamma)$ is a finitely generated free abelian
group.
\item \label{h3}
The map $\Psi_\Gamma\colon\hol_\Z(\Gamma)\to\gr(P_\Gamma)$ is an
isomorphism of graded Lie rings.
\end{enumerate}
\end{theorem}

\begin{proof}
\ref{h1} With $Q$, $m$, and $\Omega=K_{m+2}\setminus\{vw\}$ as in
Section~\ref{sec:general-pullback}, the flats of codimension two of
$\A_\Omega$ are those of $\A_{K_{Q\cup\{v\}}}$, those of
$\A_{K_{Q\cup\{w\}}}$, and the pairs $\{H_{iv},H_{jw}\}$ with $i,j\in Q$;
for $i=j$ this uses that $H_{vw}\notin\A_\Omega$. By
Lemma~\ref{lem:drinfeld-kohno}, comparing presentations gives
\[
 \hol_\Z(\Omega)\cong(L_v\oplus L_w)\rtimes\frt(Q),
\]
with $\frt(Q)$ acting on $L_v$ and $L_w$ as in
$\frt(Q\cup\{v\})$ and $\frt(Q\cup\{w\})$; the relations
$[x_{iv},x_{jw}]=0$ account for the direct sum. By
Lemma~\ref{lem:holonomy-deletion}, $\hol_\Z(\Gamma)$ is the quotient of
$\hol_\Z(\Omega)$ by the ideal generated by the $x_{ij}$ with
$\{i,j\}\notin E\Gamma$, $\{i,j\}\ne\{v,w\}$, and each of these lies in
exactly one of $L_v$, $L_w$, and $\frt(Q)$. Similarly,
$\hol_\Z(\Gamma-w)$ is the quotient of
$\frt(Q\cup\{v\})=L_v\rtimes\frt(Q)$ by the corresponding
generators, and likewise for $\Gamma-v$ and $\Gamma-\{v,w\}$. The Lie ring
version of Lemma~\ref{lem:quotient} now gives the assertion, exactly as
in the proof of Theorem~\ref{thm:main}\ref{t1}.

\ref{h2} The first assertion follows from \ref{h1} by the argument in the
proof of Corollary~\ref{cor:limit}, and the second from
Lemma~\ref{lem:drinfeld-kohno}, since a limit over a finite diagram is a
subgroup of a finite direct product.

\ref{h3} For a clique $S$, the map $\Psi_{K_S}$ is a surjection between
graded abelian groups whose pieces are finitely generated and free, by
Lemma~\ref{lem:drinfeld-kohno} and Theorem~\ref{thm:gr-pullback}\ref{g3}.
Their ranks agree, by Lemmas~\ref{lem:drinfeld-kohno}
and~\ref{lem:almost-direct}: in both cases the rank in degree $k$ is
$\sum_{j=1}^{|S|-1}\phi_k(F_j)$. Hence $\Psi_{K_S}$ is an isomorphism. Since
$\Psi$ is natural with respect to the maps induced by forgetting
vertices, \ref{h2} and Theorem~\ref{thm:gr-pullback}\ref{g2} identify
$\Psi_\Gamma$ with the map of limits induced by the isomorphisms
$\Psi_{K_S}$, which is an isomorphism.
\end{proof}

\begin{remark}
\label{rem:holonomy}
Theorem~\ref{thm:holonomy} computes the holonomy Lie algebra of a graphic
arrangement over $\Z$ and identifies it with
the associated graded Lie ring of $P_\Gamma$. Parts~\ref{h1} and~\ref{h2}
are purely algebraic. Combined with the $1$-formality of arrangement
groups and \cite[\S1.5]{PapadimaSuciu04}, they give a second proof of
part~\ref{h3}, and hence of Theorem~\ref{thm:gr-pullback}\ref{g3}, now
relying on formality.
\end{remark}

\begin{corollary}
\label{cor:separator-lie}
Let $V_0$, $V_1$, and $V_2$ be as in Corollary~\ref{cor:separator}. Then
the maps induced by forgetting vertices give isomorphisms of graded Lie
rings
\begin{gather*}
 \gr(P_\Gamma)\xrightarrow{\ \cong\ }
 \gr(P_{\Gamma[V_1]})\times_{\gr(P_{\Gamma[V_0]})}\gr(P_{\Gamma[V_2]}),\\
 \hol_\Z(\Gamma)\xrightarrow{\ \cong\ }
 \hol_\Z(\Gamma[V_1])\times_{\hol_\Z(\Gamma[V_0])}\hol_\Z(\Gamma[V_2]),
\end{gather*}
compatible with the maps $\Psi$. Consequently,
$\phi_k(P_\Gamma)+\phi_k(P_{\Gamma[V_0]})
=\phi_k(P_{\Gamma[V_1]})+\phi_k(P_{\Gamma[V_2]})$ for all $k\ge1$.
\end{corollary}

\begin{proof}
The two isomorphisms follow from Theorem~\ref{thm:gr-pullback}\ref{g2}
and Theorem~\ref{thm:holonomy}\ref{h2}, respectively, by the argument in
the proof of Corollary~\ref{cor:separator}; compatibility with $\Psi$
follows from its naturality. The deletion map
$P_{\Gamma[V_1]}\to P_{\Gamma[V_0]}$ is a composite of vertex-deletion
maps, hence surjective (Remark~\ref{rem:two-deletions}), and so is the
induced map on each $\gr_k$. The rank formula follows, since all the groups
$\gr_k$ involved are finitely generated.
\end{proof}

Lima-Filho and Schenck prove that rational holonomy Lie algebras of graphs
glued along suitable subgraphs form pullback diagrams
\cite[Thm.~2.4]{LimaFilhoSchenck}. In the proof of
\cite[Thm.~1.2]{LimaFilhoSchenck} they apply this with $V_1=V\setminus\{u\}$
and $V_2$ the closed neighborhood of a vertex $u$, and the resulting
identity for the LCS ranks is \cite[Cor.~2.5]{LimaFilhoSchenck}.
Theorem~\ref{thm:holonomy}\ref{h1} and Corollary~\ref{cor:separator-lie}
give an integral version of this pullback for every separation of the
vertex set as above, obtained without using formality, and
Corollary~\ref{cor:separator} lifts it to the groups themselves.

\raggedbottom

\end{document}